\documentclass[11pt]{amsart}
\usepackage{amsmath,amssymb,mathtools,geometry}
\usepackage{microtype}
\AtBeginDocument{%
  \setlength{\abovedisplayskip}{8pt plus 3pt minus 2pt}%
  \setlength{\belowdisplayskip}{8pt plus 3pt minus 2pt}%
  \setlength{\abovedisplayshortskip}{4pt plus 2pt}%
  \setlength{\belowdisplayshortskip}{6pt plus 2pt minus 2pt}%
  \setlength{\emergencystretch}{1em}%
}
\usepackage[hidelinks]{hyperref}
\newtheorem{theorem}{Theorem}[section]
\newtheorem{lemma}[theorem]{Lemma}
\newtheorem{proposition}[theorem]{Proposition}
\newtheorem{corollary}[theorem]{Corollary}
\theoremstyle{definition}\newtheorem{definition}[theorem]{Definition}
\theoremstyle{remark}\newtheorem{remark}[theorem]{Remark}
\numberwithin{equation}{section}
\newcommand{\R}{\mathbb R}\newcommand{\Z}{\mathbb Z}\newcommand{\T}{\mathbb T}
\newcommand{\Q}{\mathbb Q}\newcommand{\N}{\mathbb N}\newcommand{\SL}{\mathrm{SL}}\newcommand{\ASL}{\mathrm{ASL}}
\newcommand{\Bad}{\operatorname{Bad}}\newcommand{\Sing}{\operatorname{Sing}}\newcommand{\VWA}{\operatorname{VWA}}
\newcommand{\covol}{\operatorname{covol}}\newcommand{\diag}{\operatorname{diag}}\newcommand{\norm}[1]{\lVert #1\rVert}
\newcommand{\pr}{\mathrm{pr}}\newcommand{\Ad}{\operatorname{Ad}}\newcommand{\rinj}{r_{\mathrm{inj}}}
\allowdisplaybreaks[1]
\title[Infinitely badly approximable and singular affine forms]{Infinitely badly approximable and singular affine forms}
\author{Shahriar Mirzadeh}
\address{Brandeis University, Department of Mathematics, Waltham, MA, USA}
\email{shahmir@brandeis.edu}
\date{December 2026}
\begin{document}
\begin{abstract}
We determine the Hausdorff and packing dimensions of
the set of infinitely badly approximable affine forms
with an arbitrary prescribed nonintegral shift. For
$m\times n$ matrices with $m+n\ge3$, both dimensions
are equal to
$D=mn-mn/(m+n)$, the dimension of the set of homogeneous
singular matrices. This result and its consequence for
the space of affine lattices resolve two conjectures
of Taehyeong Kim.

We also show that the same dimension formula holds
for singular affine forms with a prescribed nonintegral
rational shift, attaining an upper bound of Aggarwal.
In both problems, the dimension remains unchanged
when matrices that are very well approximable in the
homogeneous sense are excluded. Further results concern
simultaneous infinite bad approximability with respect
to several shifts and prescribed rates of divergence
of lattice trajectories. For each prescribed nonintegral
shift, we also obtain full-dimensional families of
non-very-well-approximable singular matrices for which
the set of infinitely badly approximable shifts is null
or conull, respectively.

The proofs rely on a common Cantor construction that
tracks a short primitive lattice vector subject to
arithmetic restrictions on its integer label. The key
ingredient is effective equidistribution along expanding
horospheres in the quotient by the marked line, which
allows us to select successive short vectors while
preserving the required arithmetic conditions.
\end{abstract}
\maketitle
\section{Introduction}

Fix positive integers $m,n$ with $d=m+n\ge3$.
For $x\in\R^m$, write
\[
 \norm{x}_{\Z^m}
 =\min_{p\in\Z^m}\norm{x-p}_\infty.
\]
Given a shift $b\in\R^m$, we say that a matrix
$A\in M_{m,n}(\R)$ is \emph{infinitely badly
approximable with shift $b$} if
\[
 \lim_{\substack{q\in\Z^n\\\norm q_\infty\to\infty}}
 \norm q_\infty^{n/m}\,\norm{Aq-b}_{\Z^m}=\infty.
\]
We denote the set of all such matrices by
$\Bad_b(\infty)$ and the set of all such pairs
$(A,b)$ by $\Bad(\infty)$.

A closely related homogeneous notion is singularity.
A matrix $A\in M_{m,n}(\R)$ is \emph{singular} if,
for every $\varepsilon>0$ and all sufficiently large
$Q$, there exists $q\in\Z^n$ satisfying
\[
 0<\norm q_\infty\le Q,\qquad
 \norm{Aq}_{\Z^m}\le\varepsilon Q^{-n/m}.
\]
Write $\Sing(m,n)$ for the set of singular matrices.

Dani \cite{Dani} characterized singularity in terms
of divergent lattice trajectories. The Hausdorff
dimension of the singular set was subsequently
determined by Cheung \cite{Cheung},
Cheung--Chevallier \cite{CC}, and
Das--Fishman--Simmons--Urba\'nski \cite{DFSU}
in successively greater generality. Write
\[
 D=mn-\frac{mn}{m+n},\qquad
 \kappa=\frac1m+\frac1n.
\]
Here $\kappa$ is the expansion rate of the shear parameters
under the diagonal flow introduced in Section~\ref{sec:prelim}.

Combining Kim's inclusion
\cite[Theorem~1.1 and Remark~1.2]{Kim} with the dimension
formula \cite[Theorem~3.1]{DFSU}, we have
\begin{equation}\label{eq:upper}
 \Bad_b(\infty)\subset\Sing(m,n),\qquad
 \dim_H\Sing(m,n)=\dim_P\Sing(m,n)=D.
\end{equation}
Consequently, both the Hausdorff and packing dimensions
of $\Bad_b(\infty)$ are at most $D$. Kim conjectured
that the Hausdorff dimension upper bound is attained
for every nonintegral shift $b$ and proved this
conjecture when $m=1$
\cite[Conjecture~1 and Theorem~1.4]{Kim}.

Our first main result establishes Kim's conjecture
in full generality. Moreover, the dimension remains
unchanged if we exclude all matrices that are very
well approximable in the homogeneous sense.

Recall that a matrix $A$ is \emph{very well approximable}
if there exists $\omega>n/m$ such that
\[
 \norm{Aq}_{\Z^m}\le\norm q_\infty^{-\omega}
\]
for infinitely many nonzero $q\in\Z^n$. We denote
the set of such matrices by $\VWA(m,n)$.
For the relation between homogeneous and inhomogeneous
Diophantine exponents, see \cite{BL}.

\begin{theorem}[Prescribed shift]\label{thm:main}
For every $b\in\R^m\setminus\Z^m$,
\[
 \dim_H\Bad_b(\infty)=\dim_P\Bad_b(\infty)=D.
\]
Moreover, $\Bad_b(\infty)\setminus\VWA(m,n)$
contains a compact set of Hausdorff and packing
dimension $D$.
\end{theorem}

\subsection{Uniform approximation to a rational shift}

We next consider the problem of uniform approximation
to a prescribed shift. For $\xi\in\R^m$, let
$\Sing_\xi(m,n)$ consist of the matrices $A$ such that,
for every $\varepsilon>0$ and all sufficiently large $Q$,
there exist $p\in\Z^m$ and $q\in\Z^n$ satisfying
\begin{equation}\label{eq:sing}
 0<\norm q_\infty\le Q,\qquad
 \norm{Aq-p-\xi}_\infty\le\varepsilon Q^{-n/m}.
\end{equation}

The study of dimension problems for singular affine
forms, including the case of a prescribed shift, was
proposed in \cite[Section~5.8]{DFSU}. Aggarwal
\cite[Corollary~1.5]{Agg} proved that
\[
 \dim_P\Sing_\xi(m,n)\le D
 \qquad\text{for every }\xi\in\R^m.
\]
See also \cite{HKN} for related existence results.

Our next theorem shows that Aggarwal's upper bound
is sharp for every nonintegral rational shift, even under a
quantitative strengthening of \eqref{eq:sing}.

\begin{theorem}[Singular affine forms with rational shift]
\label{thm:rat}
For every $\xi\in\Q^m\setminus\Z^m$,
\[
 \dim_H\Sing_\xi(m,n)=\dim_P\Sing_\xi(m,n)=D.
\]
Moreover, for every $0<\alpha<1$, there exist constants
$c>0$, $Q_0>1$, and a compact set
\[
 K\subset\Sing_\xi(m,n)\setminus\VWA(m,n),
 \qquad \dim_H K=\dim_P K=D,
\]
such that for every $A\in K$ and every $Q\ge Q_0$,
there exists $q\in\Z^n$ satisfying
\begin{equation}\label{eq:rationalquant}
 0<\norm q_\infty\le Q,\qquad
 \norm{Aq-\xi}_{\Z^m}
 \le Q^{-n/m}\exp\bigl(-c(\log Q)^\alpha\bigr).
\end{equation}
\end{theorem}

In particular, when $(m,n)=(2,1)$, the set of singular
columns with any prescribed nonintegral rational shift
has Hausdorff and packing dimension $4/3$, even under
the stronger approximation condition
\eqref{eq:rationalquant}.

Although Theorems~\ref{thm:main} and \ref{thm:rat}
concern opposite forms of approximation, their proofs
rely on the same construction. In
Theorem~\ref{thm:main}, a short dual lattice vector
obstructs approximation to $b$, whereas in
Theorem~\ref{thm:rat}, a short primal lattice vector
in a prescribed residue class supplies an approximation
to $\xi$.

\subsection{Finite families of shifts}

We now ask whether a matrix can be infinitely badly
approximable with respect to several prescribed shifts
simultaneously.

Write $\T=\R/\Z$. For a nonempty finite family
$\mathcal B\subset\T^m\setminus\{0\}$, put
\[
 E(\mathcal B)
 =\bigcap_{b\in\mathcal B}\Bad_b(\infty).
\]
We say that $\mathcal B$ admits a \emph{common obstruction}
if there exists $y\in\Z^m$ such that
\[
 b\cdot y\ne0\quad\text{in }\T
 \qquad\text{for every }b\in\mathcal B.
\]
Under this condition, imposing simultaneous
infinite bad approximability causes no further
loss of dimension.

\begin{theorem}[Finite families]\label{thm:finite}
If $\mathcal B$ admits a common obstruction, then
$E(\mathcal B)\setminus\VWA(m,n)$ contains a compact
set of Hausdorff and packing dimension $D$.
In particular,
\[
 \dim_H E(\mathcal B)=\dim_P E(\mathcal B)=D.
\]
\end{theorem}

For example, suppose that $b_0\in\T^m$ has order
$N>1$. Then there exists $y\in\Z^m$ such that
$b_0\cdot y=1/N$ in $\T$. Any such $y$ is a common
obstruction for all nonzero elements of the cyclic
subgroup generated by $b_0$.

For planar columns, the existence of a common
obstruction completely determines the dimension
of $E(\mathcal B)$.

\begin{corollary}[Planar dichotomy]\label{cor:planar}
For $(m,n)=(2,1)$,
\[
 \dim_H E(\mathcal B)=\dim_P E(\mathcal B)=
 \begin{cases}
 \dfrac{4}{3},&\text{if a common obstruction exists},\\[3pt]
 0,&\text{otherwise}.
 \end{cases}
\]
In the second case, $E(\mathcal B)$ consists precisely
of the rational columns whose cyclic subgroup in
$\T^2$ is disjoint from $\mathcal B$.
\end{corollary}

To illustrate this dichotomy, consider the three
nonzero elements of order two in $\T^2$,
\[
 b_1=(1/2,0),\qquad
 b_2=(0,1/2),\qquad
 b_3=(1/2,1/2).
\]
The vectors $(1,1)$, $(1,0)$, and $(0,1)$ are common
obstructions for $\{b_1,b_2\}$, $\{b_1,b_3\}$, and
$\{b_2,b_3\}$, respectively. However, the three shifts
admit no common obstruction, since $y_1$, $y_2$, and
$y_1+y_2$ cannot all be odd.

Thus every pairwise intersection has Hausdorff and
packing dimension $4/3$, whereas the triple intersection
consists precisely of the rational columns of odd order
in $\T^2$ and hence has dimension zero.
\subsection{Pairs and affine lattices}

Allowing the shift $b$ to vary, we obtain the dimension
of the set of all infinitely badly approximable pairs.

\begin{corollary}[Variable shifts]\label{cor:pair}
We have
\[
 \dim_H\Bad(\infty)=\dim_P\Bad(\infty)=D+m.
\]
\end{corollary}

This result has a dynamical interpretation in the space
of affine unimodular lattices. Let
\[
 X=\ASL_d(\R)/\ASL_d(\Z),
 \qquad \ASL_d(\R)=\SL_d(\R)\ltimes\R^d,
\]
and consider the diagonal flow
\[
 a_t=\diag(e^{t/m}I_m,e^{-t/n}I_n).
\]
For $x\in X$, let $\Delta(x)=\min_{w\in x}\norm w$
denote the distance from the origin to the affine
lattice $x$.

\begin{corollary}[Affine lattices]\label{cor:aff}
Let
\[
 E=\{x\in X:\Delta(a_tx)\to\infty
              \text{ as }t\to\infty\}.
\]
Then
\[
 \dim_H E=\dim_P E=\dim X-\frac{mn}{d}.
\]
\end{corollary}

Corollary~\ref{cor:aff} establishes Kim's
Conjecture~2 in \cite{Kim}. We prove both corollaries
in Section~\ref{sec:affine}, first by slicing over the
shift and then by passing to local product coordinates
on the space of affine lattices.

\subsection{Quantitative escape}

The construction also allows us to control the rates
at which the primal and dual lattice trajectories
escape to the cusp. Fix $b\notin\Z^m$. In
Theorem~\ref{thm:slow}, we show that both trajectories
can escape arbitrarily slowly on a compact subset of
$\Bad_b(\infty)\setminus\VWA(m,n)$ of Hausdorff and
packing dimension $D$.

Theorem~\ref{thm:quant} also gives
quantitative lower bounds on the inhomogeneous
approximation error while controlling both cusp depths.
In particular, for every $0<\alpha<1$, the inequality
\[
 \norm q_\infty^{n/m}\norm{Aq-b}_{\Z^m}
 \ge c\exp\bigl(c(\log\norm q_\infty)^\alpha\bigr)
\]
holds for all sufficiently large $\norm q_\infty$,
with some $c>0$, on a compact set of Hausdorff and
packing dimension $D$.

Furthermore, Corollary~\ref{cor:power} shows that
the subset of $\Bad_b(\infty)$ for which both cusp
depths grow on the order of $t^\alpha$ has Hausdorff
and packing dimension $D$. In the exact power-law
case, the construction gives compact subsets of
Hausdorff dimension arbitrarily close to $D$.
The precise statements and proofs are given in
Section~\ref{sec:rates}.

\subsection{The measure of the set of shifts}

For a fixed matrix $A$, Kim and Neckrasov \cite{KN}
showed that the set of shifts $b'$ for which
$A\in\Bad_{b'}(\infty)$ is either null or conull.
Corollary~\ref{cor:null-conull} shows that both
possibilities occur on compact sets of Hausdorff and
packing dimension $D$ within
$\Bad_b(\infty)\setminus\VWA(m,n)$ for each prescribed
nonintegral shift $b$. In the conull case, the
exceptional set of shifts nevertheless has full
Hausdorff dimension.

\subsection{Almost every shift}

For almost every shift, the Hausdorff dimension lower
bound in Theorem~\ref{thm:main} already follows from
known results by an averaging argument.

Indeed, the set of very singular matrices, namely
those whose uniform homogeneous exponent exceeds
$n/m$, has Hausdorff dimension $D$ by
\cite[Theorem~3.4]{DFSU}. Fix $0<s<D$ and choose
an $s$-Frostman probability measure $\mu$ supported
on a compact subset of this set.

By \cite[Theorem~1.5 and the preceding discussion]{Kim},
for every very singular matrix $A$, the set of shifts
$b\in[0,1]^m$ for which $A\in\Bad_b(\infty)$ has
full Lebesgue measure. Fubini's theorem therefore gives
\[
 \mu(\Bad_b(\infty))=1
 \qquad\text{for almost every }b\in[0,1]^m.
\]
By the Frostman property,
$\dim_H\Bad_b(\infty)\ge s$ for almost every $b$.
Letting $s\uparrow D$ along a sequence gives the
desired lower bound for almost every shift.

This argument leaves open the case of a prescribed
shift, which may belong to the exceptional null set.
Moreover, since every very singular matrix is very
well approximable, it cannot yield the non-VWA
conclusion of Theorem~\ref{thm:main}.

\subsection{Proof outline}

The lower bounds follow from a common Cantor construction
(Proposition~\ref{prop:iterate}). At each stage we keep a
marked primitive lattice vector short and choose its successor
subject to an arithmetic condition on the integer label.
For Theorem~\ref{thm:main}, a short dual vector obstructs
approximation to $b$ when its character stays away from zero.
For Theorem~\ref{thm:rat}, a short primal vector in a prescribed
residue class supplies an approximation to the shift.

The main difficulty is to find enough successors at every stage.
Building on the short-vector constructions of
\cite{Cheung,CC,Kim}, we restrict the shear parameters to a tube
on which the marked vector stays short for time $T$. The key
observation is that, in the quotient by the marked line, the
remaining parameters range over a neighborhood in the full
expanding horospherical subgroup of a diagonal flow.
Effective equidistribution in one lower dimension produces
a short primitive quotient vector. A lift and the marked vector
form a primitive pair. We choose an integer combination of
the pair satisfying the required arithmetic condition.

At starting depth $k$, the tube has volume $e^{-T+O(k)}$,
and a proportion at least $e^{-Ck}$ admits a successor.
At relative scale $e^{-\kappa T}$ this gives at least
\[
 \exp\bigl((\kappa mn-1)T-O(k)\bigr)
 =\exp\bigl(\kappa DT-O(k)\bigr)
\]
children. Taking $T=k^2$ makes the accumulated losses
negligible and yields the dimension $D$.

We state the construction in Section~\ref{sec:construction},
derive its applications in Sections~\ref{sec:fixed} and~\ref{sec:rates},
and prove it in Sections~\ref{sec:iteration} and~\ref{sec:replace}
and Appendix~\ref{app:target}. Section~\ref{sec:further}
addresses exceptional shifts, the null and conull alternatives,
and the remaining question for irrational shifts.

\medskip
\noindent\textbf{AI-use declaration.}
ChatGPT (GPT-6.2) was used as an auxiliary tool in
checking mathematical arguments and revising the
exposition. The author takes full responsibility for
the mathematical content of the manuscript.

\section{Preliminaries}\label{sec:prelim}
Unless otherwise specified, use Euclidean vector norms, Frobenius norms for shear parameters and operator norms for linear maps. The notation $\ll,\gg,\asymp$ allows positive multiplicative constants independent of the stage and branch. Lebesgue measure is denoted by $|\cdot|$.
\subsection{Dual lattices and characters}
The primal trajectory and its dual (with the coordinate blocks interchanged) are
\[
 \Lambda_t^\pr(A)=a_t\begin{pmatrix}I_m&A\\0&I_n\end{pmatrix}\Z^d,
 \qquad \Lambda_t(A)=J(\Lambda_t^\pr(A))^* .
\]
Here $J$ interchanges the blocks and $\Gamma^*$ is the dual of $\Gamma$.
Write $\lambda_i(\Gamma)$ for its Euclidean successive minima. Define the cusp depths by
\[
 H_A(t)=-\log\lambda_1(\Lambda_t(A)),\qquad
 H_A^\pr(t)=-\log\lambda_1(\Lambda_t^\pr(A)).
\]
We say that a lattice trajectory escapes to the cusp if its depth tends to infinity.

Write $E^+=\R^n\times\{0\}$, $E^-=\{0\}\times\R^m$ and define
\[
 g_t=\diag\bigl(e^{t/n}I_n,e^{-t/m}I_m\bigr),\qquad
 u(x)=\begin{pmatrix}I_n&x\\0&I_m\end{pmatrix}
 \quad (x\in M_{n,m}(\R)).
\]
Then
\begin{align}
 \Lambda_t(A)&=g_tu(-A^T)\Z^d\notag\\
 &=\bigl\{\bigl(e^{t/n}(z-A^Ty),e^{-t/m}y\bigr):
       (z,y)\in\Z^n\times\Z^m\bigr\},\label{eq:dual}\\
 g_tu(x)g_{-t}&=u(e^{\kappa t}x).\label{eq:conj}
\end{align}
For $w=(w^+,w^-)\in E^+\oplus E^-$, the superscripts indicate its expanding and contracting components. The first block expands under $g_t$ and the second contracts. A perturbation $x$ applied at time $t$ thus corresponds, by \eqref{eq:conj}, to the smaller perturbation $e^{-\kappa t}x$ of the original parameter.

For an integer label $(z,y)\in\Z^n\times\Z^m$, define $\chi_b(z,y)=b\cdot y\pmod1$ and write $\norm{\cdot}_\T$ for distance to the nearest integer. More generally, an invertible map $L$ transports a character $\chi$ on $\Lambda$ to the character $\chi\circ L^{-1}$ on $L\Lambda$. Thus on the dual trajectory
$\chi_b\big(e^{t/n}(z-A^Ty),e^{-t/m}y\big)=b\cdot y\pmod1$.
\begin{lemma}[Inhomogeneous obstruction]\label{lem:transfer}
Suppose for all sufficiently large $t$ there is $v_t\in\Lambda_t(A)$ with $\norm{\chi_b(v_t)}_\T\ge c>0$ and $\norm{v_t}\le r(t)$, where $r(t)\to0$. Then $A\in\Bad_b(\infty)$. More precisely, for $Q=\norm q_\infty$ sufficiently large,
\begin{equation}\label{eq:obst}Q^{n/m}\norm{Aq-b}_{\Z^m}\ge\frac{c}{mr(n\log Q)}-\frac nm.\end{equation}
\end{lemma}
\begin{proof}
Write $Q=\norm q_\infty$ and take $t=n\log Q$. By \eqref{eq:dual} the short vector at this time has the form $(Q(z-A^Ty),Q^{-n/m}y)$, so
\[
 Q\norm{A^Ty-z}_\infty\le r(t),\qquad Q^{-n/m}\norm y_\infty\le r(t).
\]
Choose an integer $p$ nearest to $Aq-b$. Modulo integers, $b\cdot y$ equals
$q\cdot(A^Ty-z)-y\cdot(Aq-p-b)$. The two displayed bounds give
$c\le\norm{b\cdot y}_\T \le n r(t)+m r(t)Q^{n/m}\norm{Aq-b}_{\Z^m}$.
Solving for the inhomogeneous product gives \eqref{eq:obst}. Its lower bound tends to infinity with $Q$.
\end{proof}
\subsection{Primitive vectors and duality}
A nonzero vector $v$ in a lattice $\Lambda$ is primitive if $\Lambda\cap\R v=\Z v$. A pair of lattice vectors is primitive if it extends to a basis of $\Lambda$.
\begin{lemma}[Projection along a primitive vector]\label{lem:projection}
Let $\Lambda$ be unimodular and $v=re_d\in\Lambda$ primitive, $r>0$. If $\Gamma$ is its orthogonal projection onto $e_d^\perp$, then
\begin{equation}\label{eq:proj}\covol(\Gamma)=r^{-1},\qquad \lambda_1(\Gamma)\gg_d\lambda_1(\Lambda)^2/r.\end{equation}
\end{lemma}
\begin{proof}
Extend $v$ to a lattice basis and compute its determinant. For nonzero $w\in\Gamma$, choose a lift $\widetilde w\in\Lambda$. The rank-two lattice generated by $v,\widetilde w$ has covolume $r\norm w$ and first minimum at least $\lambda_1(\Lambda)$. Minkowski's first theorem in its span gives $r\norm w\gg\lambda_1(\Lambda)^2$. Minimize over $w$.
\end{proof}
\begin{lemma}[Three lifts]\label{lem:character}
Let $\chi:\Lambda\to\T$ be a character and $u,v\in\Lambda$. If $0<c<1/4$ and $\norm{\chi(v)}_\T\ge c$, then
\[\max_{p\in\{0,1,2\}}\norm{\chi(u+pv)}_\T\ge c.\]
\end{lemma}
\begin{proof}
Otherwise choose representatives $x_0,x_1,x_2\in(-c,c)$ of the three values. The differences $x_1-x_0$ and $x_2-x_1$ are both in $(-1/2,1/2)$ and represent $\chi(v)$. They are therefore equal and have absolute value at least $c$, contradicting $|x_2-x_0|<2c$.
\end{proof}
\begin{lemma}[Primal and dual depths]\label{lem:duality}
For every unimodular lattice $\Gamma$,
\begin{equation}\label{eq:duality}\lambda_1(\Gamma)^{d-1}\ll_d\lambda_1(\Gamma^*)\ll_d\lambda_1(\Gamma)^{1/(d-1)}.\end{equation}
In particular, if either $H_A(t)=o(t)$ or $H_A^\pr(t)=o(t)$, then $A\notin\VWA(m,n)$.
\end{lemma}
\begin{proof}
By Minkowski's second theorem,
\[
 \prod_{i=1}^d\lambda_i(\Gamma)\asymp_d1.
\]
Since the successive minima are nondecreasing, we obtain
\[
 \lambda_1(\Gamma)^{-1/(d-1)}
 \ll_d\lambda_d(\Gamma)
 \ll_d\lambda_1(\Gamma)^{-(d-1)}.
\]
Combining these estimates with the transference inequality
\[
 \lambda_1(\Gamma^*)\asymp_d\lambda_d(\Gamma)^{-1}
\]
(see \cite{Cassels}) gives \eqref{eq:duality}.
Taking negative logarithms shows that
$H_A(t)=o(t)$ if and only if $H_A^\pr(t)=o(t)$.

Now suppose that $A\in\VWA(m,n)$. Then there exists
$\omega>n/m$ such that
\[
 \norm{Aq}_{\Z^m}\le Q^{-\omega},
 \qquad Q=\norm q_\infty,
\]
for infinitely many nonzero $q\in\Z^n$.
For each such $q$, choose $p\in\Z^m$ satisfying
$\norm{Aq-p}_\infty\le Q^{-\omega}$ and take
\[
 t=\frac{mn(1+\omega)}{d}\log Q.
\]
The corresponding vector in $\Lambda_t^\pr(A)$ satisfies
\[
 \norm{\bigl(e^{t/m}(Aq-p),e^{-t/n}q\bigr)}
 \ll Q^{-(m\omega-n)/d}.
\]
Consequently,
\[
 H_A^\pr(t)\ge
 \frac{m\omega-n}{mn(1+\omega)}t-O(1)
\]
along an unbounded sequence of times. Since $m\omega>n$,
this contradicts $H_A^\pr(t)=o(t)$.
\end{proof}

\section{The main construction proposition}\label{sec:construction}
We first formulate a construction that will be used
to prove our main results. Its proof is given in
Section~\ref{sec:iteration}. Throughout, fix
$0<r_0<1/10$.

At each stage of the construction, we work with a
unimodular lattice and a distinguished primitive
vector, which we call the marked vector. By keeping
this vector short and imposing an arithmetic condition
on its integer label, we obtain the desired obstruction
or approximation. We also impose a lower bound on the
first minimum of the lattice to control the rate of
escape to the cusp.

\begin{definition}[State of depth $k$]
A state of depth $k$ consists of a unimodular lattice $\Lambda$ and a primitive vector $v\in\Lambda$ such that
\begin{equation}\label{eq:state}
 v\in E^-,\qquad e^{-3k}\le\norm v\le e^{-k},\qquad
 \lambda_1(\Lambda)\ge e^{-10dk}.
\end{equation}
\end{definition}

For $B\in M_{n,m}(\R)$, put
\[
 L_t(B)=g_tu(B)\Z^d.
\]
We call $\mathbf v\in\Z^d$ the label of the vector
$v=g_tu(B)\mathbf v$.

For each stage $j$, let $S_j\subset\Z^d$ be a set of primitive labels. Given depths $k_j$ and $k_{j+1}$, impose the following purely arithmetic condition: for every primitive pair $(\mathbf v,\mathbf u)$ in $\Z^d$ with $\mathbf v\in S_j$, there are integers $p,q$ satisfying
\begin{equation}\label{eq:arithchoice}
 p\mathbf v+q\mathbf u\in S_{j+1},\qquad
 |p|\le2,\quad 1\le q\le e^{k_{j+1}/2},\quad \gcd(p,q)=1.
\end{equation}
We call this the \emph{selection property}. Since
$(\mathbf v,\mathbf u)$ extends to a basis of $\Z^d$,
the coprimality of $p$ and $q$ ensures that the
successor $p\mathbf v+q\mathbf u$ is primitive.

The selection property allows us to preserve the
required arithmetic condition on the label of the
marked vector from one stage to the next. In our
applications, this condition involves a single
character, several characters simultaneously, or
a prescribed residue class.

\begin{proposition}[Cantor construction]\label{prop:iterate}
There exist constants $k_0,M_0,C_*>0$, depending only on $m,n,r_0$, with the following property. Let $k_j\to\infty$ and $T_j>0$ satisfy
\begin{equation}\label{eq:seq}
 k_1\ge k_0,\qquad
 k_j\le k_{j+1}\le2k_j,\qquad
 T_j\ge M_0k_j.
\end{equation}
Fix $t_1>0$, set $t_{j+1}=t_j+T_j$, and assume that
\begin{equation}\label{eq:ratio}
 \frac{T_j}{t_j}\to0.
\end{equation}
Define the accumulated dimension-loss parameter by
\[
 \sigma=\limsup_{j\to\infty}\frac{\sum_{i<j}k_i}{t_j}.
\]
Assume that $(L_{t_1}(B_1),v_1)$ is a state of depth
$k_1$ with label in $S_1$, and that the selection
property holds.

Then there exists a nonempty compact set
$K\subset M_{n,m}(\R)$ with the following properties.
\begin{enumerate}
\item $\dim_H K\ge D-C_*\sigma$, where $C_*$
is independent of the sequences and the sets $S_j$.

\item For every $B\in K$ and $t\in[t_j,t_{j+1}]$,
the lattice $L_t(B)$ contains a vector with label
in $S_j$ and norm $\ll e^{-k_j}$.

\item Uniformly for $B\in K$ and $t\in[t_j,t_{j+1}]$,
\begin{equation}\label{eq:depth}
 k_j-O(1)\le-\log\lambda_1(L_t(B))
 \le10dk_j+T_j/m+O(1).
\end{equation}
\end{enumerate}
\end{proposition}

\subsection{Stage lengths and consequences}
\begin{remark}[Standard stage lengths]\label{rem:standard}
Under \eqref{eq:seq}, the condition $k_j/T_j\to0$
implies $\sigma=0$. Indeed, for every $\varepsilon>0$,
we have $k_i\le\varepsilon T_i$ for all sufficiently
large $i$, and hence
\[
 \sum_{i<j}k_i
 \le O_\varepsilon(1)+\varepsilon(t_j-t_1).
\]
Dividing by $t_j$ and letting $j\to\infty$, then
$\varepsilon\downarrow0$, gives $\sigma=0$.

In particular, for sufficiently large $k_1$, the choice
\[
 k_j=k_1+j-1,\qquad T_j=k_j^2
\]
satisfies \eqref{eq:seq}--\eqref{eq:ratio} with
$\sigma=0$, since
\[
 t_j\asymp j^3,\qquad T_j\asymp j^2,
 \qquad k_j/T_j\to0.
\]

Moreover, under \eqref{eq:seq}--\eqref{eq:ratio},
we have $k_j+T_j=o(t_j)$. Thus \eqref{eq:depth} gives
\[
 -\log\lambda_1(L_t(B))=o(t)
\]
uniformly for $B\in K$. In the dual construction,
$B=-A^T$, so Lemma~\ref{lem:duality} gives
$A\notin\VWA(m,n)$. The same conclusion holds in the
primal construction, where we interchange $m$ and $n$
and take $B=A$.
\end{remark}

\begin{remark}[Power-law stage lengths]\label{rem:powers}
Given $0<\alpha<\beta<1$, put
\begin{equation}\label{eq:powerschedule}
 k_j=(J+j)^{\alpha/(1-\beta)},\qquad
 T_j=(J+j)^{\beta/(1-\beta)}.
\end{equation}
Since $k_{j+1}/k_j\to1$ and $T_j/k_j\to\infty$,
condition \eqref{eq:seq} holds for sufficiently large
$J$. Summing the stage lengths gives
\[
 t_j\asymp j^{1/(1-\beta)}.
\]
Consequently, $T_j/t_j\to0$ and, by
Remark~\ref{rem:standard}, $\sigma=0$.
Since $t_{j+1}/t_j\to1$, we also have
\[
 k_j\asymp t^\alpha,\qquad T_j\asymp t^\beta
 \qquad(t_j\le t\le t_{j+1})
\]
uniformly for all sufficiently large $j$.
\end{remark}

\section{Proofs of the main dimension theorems}\label{sec:fixed}
In each application of Proposition~\ref{prop:iterate},
we specify the sets $S_j$ of admissible labels, construct
an initial state, and verify the selection property.
We then deduce the desired Diophantine conclusions
from the resulting Cantor set.

For infinitely badly approximable affine forms, we
apply the construction to the dual trajectory by
setting $A=-B^T$. For singular affine forms with a
prescribed rational shift, we interchange the roles
of $m$ and $n$ and apply the construction directly
to the primal trajectory.

\subsection{One prescribed shift}
\begin{proof}[Proof of Theorem~\ref{thm:main}]
Fix $b\in\R^m\setminus\Z^m$. Choose $i$ such that
$b_i\notin\Z$ and put $c=\min\{\norm{b_i}_\T,1/8\}$.
For every $j$, take
\[
 S_j=S:=\{(z,y)\in\Z^n\times\Z^m:
 (z,y)\text{ primitive},\ \norm{b\cdot y}_\T\ge c\}.
\]
By Remark~\ref{rem:standard}, the sequences
$k_j=k_1+j-1$ and $T_j=k_j^2$ satisfy
\eqref{eq:seq}--\eqref{eq:ratio} with $\sigma=0$
for sufficiently large $k_1$.

\smallskip
\noindent\emph{Initial state.}
Take $B_1=0$ and $t_1=mk_1$. The label $(0,e_i)\in S$
corresponds to the primitive vector
$v_1=(0,e^{-k_1}e_i)\in E^-$. Since
\[
 \norm{v_1}=\lambda_1(L_{t_1}(B_1))=e^{-k_1},
\]
the pair $(L_{t_1}(B_1),v_1)$ is a state of depth $k_1$.

\smallskip
\noindent\emph{Arithmetic selection.}
Let $(\mathbf v,\mathbf u)$ be a primitive pair in
$\Z^d$ with $\mathbf v\in S$. By
Lemma~\ref{lem:character}, there exists $p\in\{0,1,2\}$
such that
\[
 \norm{\chi_b(\mathbf u+p\mathbf v)}_\T\ge c.
\]
Since $\mathbf u+p\mathbf v$ is primitive, it belongs
to $S$. Thus \eqref{eq:arithchoice} holds with $q=1$.

\smallskip
\noindent\emph{Application of the Cantor construction.}
Let $K_B\subset M_{n,m}(\R)$ be the compact set given
by Proposition~\ref{prop:iterate}, and put
$K=\{-B^T:B\in K_B\}$. Since the map $B\mapsto-B^T$
is an isometry and $\sigma=0$, part~(1) gives
$\dim_H K\ge D$.

By part~(2), for every $A\in K$ and
$t\in[t_j,t_{j+1}]$, there exists $v_t\in\Lambda_t(A)$
such that
\[
 \norm{v_t}\ll e^{-k_j},
 \qquad \norm{\chi_b(v_t)}_\T\ge c.
\]
Since $k_j\to\infty$, Lemma~\ref{lem:transfer}
gives $K\subset\Bad_b(\infty)$.
Moreover, by part~(3) and Remark~\ref{rem:standard},
$H_A(t)=o(t)$ uniformly on $K$. Hence
Lemma~\ref{lem:duality} gives
\[
 K\subset\Bad_b(\infty)\setminus\VWA(m,n).
\]

Finally, by \eqref{eq:upper},
\[
 D\le\dim_H K
 \le\dim_H\Bad_b(\infty)
 \le\dim_P\Bad_b(\infty)
 \le D.
\]
Together with
$\dim_H K\le\dim_P K\le\dim_P\Bad_b(\infty)$,
this proves all the asserted dimension equalities.
\end{proof}

\subsection{A prescribed rational residue class}
\begin{proof}[Proof of Theorem~\ref{thm:rat}]
Let $N\ge2$ be the order of $\xi$ in $\T^m$ and put
$a=N\xi\in\Z^m$. By minimality of $N$,
$\gcd(a_1,\ldots,a_m,N)=1$.

We apply Proposition~\ref{prop:iterate} with $m$ and $n$
interchanged, so that the corresponding trajectory is
$\Lambda_t^\pr(A)$. For every $j$, take
\[
 S_j=S:=\{(P,R)\in\Z^m\times\Z^n:
 (P,R)\text{ primitive},\
 (P,R)\equiv(-a,0)\pmod N\}.
\]
Given $0<\alpha<1$, fix $\alpha<\beta<1$ and choose
the sequences in \eqref{eq:powerschedule}.
By Remark~\ref{rem:powers}, for sufficiently large $J$
these sequences satisfy \eqref{eq:seq}--\eqref{eq:ratio}
with $\sigma=0$. Increasing $J$ if necessary, we may
also assume that $k_1\ge2\log N$.

\smallskip
\noindent\emph{Initial state.}
Let $A_0$ have first column $\xi$ and all other columns
zero, and take $t_1=2nk_1$. The gcd condition ensures
that $(-a,Ne_1)\in S$. Since $A_0(Ne_1)=a$, the
corresponding vector is
\[
 v_1=(0,Ne^{-2k_1}e_1)\in E^-,
\]
and
\[
 e^{-3k_1}\le\norm{v_1}\le e^{-k_1}.
\]
For every nonzero label $(P,R)$, the contracting
component of the corresponding lattice vector has
norm at least $e^{-2k_1}$ if $R\ne0$, while its
expanding component has norm at least $e^{t_1/m}$
if $R=0$. Hence
\[
 \lambda_1(\Lambda_{t_1}^\pr(A_0))
 \ge e^{-2k_1}\ge e^{-10dk_1}.
\]
Thus $(\Lambda_{t_1}^\pr(A_0),v_1)$ is a state
of depth $k_1$.

\smallskip
\noindent\emph{Arithmetic selection.}
Let $(\mathbf v,\mathbf u)$ be a primitive pair
in $\Z^d$ with $\mathbf v\in S$. The vector
$\mathbf v+N\mathbf u$ is primitive and congruent
to $\mathbf v$ modulo $N$, and therefore belongs
to $S$. Since
\[
 N\le e^{k_1/2}\le e^{k_{j+1}/2},
\]
condition \eqref{eq:arithchoice} holds with
$p=1$ and $q=N$.

\smallskip
\noindent\emph{Application of the Cantor construction.}
Since $\sigma=0$ and $D$ is symmetric in $m,n$,
Proposition~\ref{prop:iterate} gives a compact set
$K\subset M_{m,n}(\R)$ with $\dim_H K\ge D$.
By part~(3) and Remark~\ref{rem:standard},
$H_A^\pr(t)=o(t)$ uniformly on $K$. Hence
Lemma~\ref{lem:duality} gives
$K\cap\VWA(m,n)=\varnothing$.

By part~(2) and Remark~\ref{rem:powers}, there exist
constants $C_1,c_1>0$ such that, for every $A\in K$
and all sufficiently large $t$, there is a vector
$v_t\in\Lambda_t^\pr(A)$ with label $(P,R)\in S$
and
\[
 \norm{v_t}\le r(t):=C_1\exp(-c_1t^\alpha).
\]
Writing $P=-a-Np$ and $R=Nq$ for $p\in\Z^m$
and $q\in\Z^n$, we obtain
\begin{equation}\label{eq:rationalmarked}
\begin{aligned}
 v_t
 &=\big(e^{t/m}(P+AR),e^{-t/n}R\big)\\
 &=N\big(e^{t/m}(Aq-p-\xi),e^{-t/n}q\big).
\end{aligned}
\end{equation}
Taking $t=n\log Q$ gives
\begin{equation}\label{eq:rational-approximation}
 \norm q_\infty\le\frac{r(t)}N Q,\qquad
 \norm{Aq-p-\xi}_\infty
 \le\frac{r(t)}N Q^{-n/m}.
\end{equation}
For sufficiently large $Q$, we have $q\ne0$.
Indeed, otherwise $R=0$ and
$P\equiv-a\not\equiv0\pmod N$, giving
$\norm{v_t}\ge e^{t/m}$, a contradiction.

Since $r(t)\to0$ and
\[
 \frac{r(n\log Q)}N
 \le\exp\big(-c(\log Q)^\alpha\big)
\]
for some $c>0$ and all sufficiently large $Q$,
\eqref{eq:rational-approximation} implies
\eqref{eq:rationalquant}, uniformly for $A\in K$.
In particular,
\[
 K\subset\Sing_\xi(m,n)\setminus\VWA(m,n).
\]

\smallskip
\noindent\emph{Upper bound.}
We show that $\Sing_\xi(m,n)\subset\Sing(m,n)$.
Fix $A\in\Sing_\xi(m,n)$ and $\varepsilon>0$.
Applying \eqref{eq:sing} with approximation constant
$\varepsilon N^{-(1+n/m)}$ and multiplying by $N$,
we obtain, for every sufficiently large $Q$,
\[
 0<\norm{Nq}_\infty\le NQ,\qquad
 \norm{A(Nq)-(Np+a)}_\infty
 \le\varepsilon(NQ)^{-n/m}.
\]
Since $NQ$ ranges over all sufficiently large scales,
it follows that $A\in\Sing(m,n)$. Consequently,
\[
 D\le\dim_H K
 \le\dim_H\Sing_\xi(m,n)
 \le\dim_P\Sing_\xi(m,n)
 \le\dim_P\Sing(m,n)=D.
\]
Since $K\subset\Sing_\xi(m,n)$, we also have
$\dim_P K=D$. This proves the theorem.
\end{proof}

\subsection{Several prescribed shifts}

\begin{proof}[Proof of Theorem~\ref{thm:finite}]
Dividing a common obstruction by the gcd of its coordinates,
we obtain a primitive common obstruction $y_0$. Put
\[
 \delta=\min_{b\in\mathcal B}\norm{b\cdot y_0}_\T>0.
\]
We use the standard sequences $k_j=k_1+j-1$ and
$T_j=k_j^2$, which satisfy \eqref{eq:seq}--\eqref{eq:ratio}
with $\sigma=0$ for sufficiently large $k_1$, by
Remark~\ref{rem:standard}.

For $j\ge1$, define
\[
 c_j=\frac{\delta}{2}(1+j^{-1}),\qquad
 \epsilon_j=c_j-c_{j+1}=\frac{\delta}{2j(j+1)},
\]
and take
\[
 S_j=\{\mathbf v\in\Z^d:\mathbf v\text{ primitive},\
 \min_{b\in\mathcal B}\norm{\chi_b(\mathbf v)}_\T\ge c_j\}.
\]

\smallskip
\noindent\emph{Initial state.}
Take $B_1=0$ and $t_1=2mk_1$. Since $c_1=\delta$,
the label $(0,y_0)$ belongs to $S_1$. The corresponding
vector is $v_1=(0,e^{-2k_1}y_0)\in E^-$.
For $k_1\ge\log\norm{y_0}$, we have
\[
 e^{-3k_1}\le\norm{v_1}\le e^{-k_1},\qquad
 \lambda_1(L_{t_1}(B_1))=e^{-2k_1}\ge e^{-10dk_1}.
\]
Thus $(L_{t_1}(B_1),v_1)$ is a state of depth $k_1$.

\smallskip
\noindent\emph{Arithmetic selection.}
Let $(\mathbf v,\mathbf u)$ be a primitive pair in
$\Z^d$ with $\mathbf v\in S_j$. For any integer $q$,
the vector $\mathbf w=\mathbf v+q\mathbf u$ is primitive.
Moreover, $\mathbf w\in S_{j+1}$ whenever
\begin{equation}\label{eq:simultaneous-character}
 \max_{b\in\mathcal B}\norm{q\chi_b(\mathbf u)}_\T
 \le\epsilon_j,
\end{equation}
since for every $b\in\mathcal B$,
\[
 \norm{\chi_b(\mathbf w)}_\T
 \ge\norm{\chi_b(\mathbf v)}_\T
     -\norm{q\chi_b(\mathbf u)}_\T
 \ge c_j-\epsilon_j=c_{j+1}.
\]
Put $s=|\mathcal B|$. By simultaneous Dirichlet
approximation on $\T^s$, there exists an integer $q$
satisfying \eqref{eq:simultaneous-character} with
\[
 1\le q\le\lceil\epsilon_j^{-1}\rceil^s
 \le(1+2j(j+1)/\delta)^s.
\]
Since the last expression grows polynomially in $j$,
taking $k_1$ sufficiently large ensures that
\[
 (1+2j(j+1)/\delta)^s\le e^{(k_1+j)/2}
 =e^{k_{j+1}/2}
\]
for every $j$. Thus \eqref{eq:arithchoice} holds with $p=1$.

\smallskip
\noindent\emph{Application of the Cantor construction.}
Let $K_B$ be the compact set given by
Proposition~\ref{prop:iterate}, and put
$K=\{-B^T:B\in K_B\}$. By part~(1) and $\sigma=0$,
we have $\dim_H K\ge D$.

By part~(2), for every $A\in K$ and
$t\in[t_j,t_{j+1}]$, there exists a vector
$v_t\in\Lambda_t(A)$ satisfying
\[
 \norm{v_t}\ll e^{-k_j},\qquad
 \min_{b\in\mathcal B}\norm{\chi_b(v_t)}_\T
 \ge c_j\ge\delta/2.
\]
Since $k_j\to\infty$, Lemma~\ref{lem:transfer},
applied to each $b\in\mathcal B$, gives
$K\subset E(\mathcal B)$. Moreover, by part~(3)
and Remark~\ref{rem:standard}, $H_A(t)=o(t)$
uniformly on $K$. Hence Lemma~\ref{lem:duality} gives
\[
 K\subset E(\mathcal B)\setminus\VWA(m,n).
\]

Fix any $b\in\mathcal B$. Since
$E(\mathcal B)\subset\Bad_b(\infty)$,
Theorem~\ref{thm:main} gives
\[
 D\le\dim_H K
 \le\dim_H(E(\mathcal B)\setminus\VWA(m,n))
 \le\dim_H E(\mathcal B)
 \le\dim_P E(\mathcal B)
 \le\dim_P\Bad_b(\infty)=D.
\]
All the asserted dimension equalities follow.
\end{proof}

\begin{lemma}[Absence of a common obstruction]
\label{lem:second-minimum}
Let $\mathcal B\subset\T^m\setminus\{0\}$ be a
nonempty finite family with no common obstruction.
If $A\in E(\mathcal B)$, then
\begin{equation}\label{eq:second-minimum}
 \lambda_2(\Lambda_t(A))\longrightarrow0
 \qquad(t\to\infty).
\end{equation}
\end{lemma}

\begin{proof}
Fix $A\in E(\mathcal B)$ and $0<\eta<1$.
By Kim's characterization
\cite[Theorem~1.1 and (1.3)]{Kim}, for every
sufficiently large $X$ and every $b\in\mathcal B$,
there exist $y_b\in\Z^m$ and $z_b\in\Z^n$ such that
\[
 \norm{A^Ty_b-z_b}_\infty
 <\eta^{1+m/n}\norm{b\cdot y_b}_\T X^{-m/n},
 \qquad
 \norm{y_b}_\infty<\norm{b\cdot y_b}_\T X.
\]
Since $\mathcal B$ is finite, the threshold for $X$
can be chosen independently of $b$. Taking
$X=\eta e^{t/m}$, we obtain vectors
\[
 v_b=\big(e^{t/n}(z_b-A^Ty_b),e^{-t/m}y_b\big)
 \in\Lambda_t(A)
\]
satisfying $\chi_b(v_b)\ne0$ and
\[
 \norm{v_b}
 \le\sqrt d\,\eta\norm{\chi_b(v_b)}_\T
 \le\sqrt d\,\eta/2.
\]

Suppose that the vectors $v_b$, $b\in\mathcal B$,
span a line. Let $v_*$ be the primitive generator
of the intersection of this line with $\Lambda_t(A)$,
and let $(z_*,y_*)$ be its integer label.
For every $b\in\mathcal B$, there exists
$\ell_b\in\Z\setminus\{0\}$ such that $v_b=\ell_bv_*$.
Consequently,
\[
 0\ne\chi_b(v_b)=\ell_b\chi_b(v_*)
 =\ell_b(b\cdot y_*)\pmod1.
\]
Thus $b\cdot y_*\ne0$ in $\T$ for every
$b\in\mathcal B$, contradicting the absence of
a common obstruction.

Hence at least two of the vectors $v_b$ are linearly
independent, and therefore
\[
 \lambda_2(\Lambda_t(A))\le\sqrt d\,\eta/2
\]
for all sufficiently large $t$. Since $\eta>0$
is arbitrary, this proves \eqref{eq:second-minimum}.
\end{proof}

\begin{proof}[Proof of Corollary~\ref{cor:planar}]
If $\mathcal B$ has a common obstruction,
Theorem~\ref{thm:finite} gives
\[
 \dim_H E(\mathcal B)=\dim_P E(\mathcal B)=4/3.
\]
Suppose otherwise and fix $A\in E(\mathcal B)$.

\smallskip
\noindent\emph{Rationality.}
By Lemma~\ref{lem:second-minimum},
$\lambda_2(\Lambda_t(A))\to0$. Since $d=3$,
the transference inequalities give
\[
 \lambda_2(\Lambda_t^\pr(A))
 \asymp\lambda_2(\Lambda_t(A))^{-1}
 \longrightarrow\infty.
\]
By Minkowski's second theorem,
\[
 \lambda_1(\Lambda_t^\pr(A))
 \ll\lambda_2(\Lambda_t^\pr(A))^{-2}
 \longrightarrow0.
\]
In particular, there exists $t_0$ such that
\begin{equation}\label{eq:planar-gap}
 \lambda_1(\Lambda_t^\pr(A))
 <\lambda_2(\Lambda_t^\pr(A))
 \qquad(t\ge t_0).
\end{equation}

We claim that the primitive label of a shortest vector,
up to sign, is constant on $[t_0,\infty)$.
Indeed, fix $t\ge t_0$ and let $v_t$ be a shortest
vector of $\Lambda_t^\pr(A)$. For every
$w\in\Lambda_t^\pr(A)\setminus\R v_t$, we have
\[
 \norm w\ge\lambda_2(\Lambda_t^\pr(A))
 >\norm{v_t}.
\]
Since $a_h\to I$ as $h\to0$, the strict gap in
\eqref{eq:planar-gap} ensures that
$\norm{a_hv_t}<\norm{a_hw}$ for all such $w$
and sufficiently small $|h|$.
Thus the primitive label of a shortest vector,
up to sign, is locally constant and hence constant
on $[t_0,\infty)$.

It follows that there exists a fixed nonzero label
$(p,q)\in\Z^2\times\Z$ such that
\[
 \lambda_1(\Lambda_t^\pr(A))
 =\norm{\big(e^{t/2}(p+Aq),e^{-t}q\big)}
 \longrightarrow0.
\]
Consequently, $p+Aq=0$ and $q\ne0$, so
$A=-p/q\in\Q^2$.

\smallskip
\noindent\emph{Characterization of rational columns.}
For $A\in\Q^2$, let
\[
 G_A=\{qA\bmod\Z^2:q\in\Z\},
\]
a finite cyclic subgroup of $\T^2$.
If $b\in G_A$, then $Aq\equiv b\pmod{\Z^2}$
for arbitrarily large integers $q$, so
$A\notin\Bad_b(\infty)$.
If $b\notin G_A$, then the finiteness of $G_A$ gives
\[
 \inf_{q\in\Z}\norm{Aq-b}_{\Z^2}>0,
\]
and hence $A\in\Bad_b(\infty)$. Therefore
\[
 E(\mathcal B)
 =\{A\in\Q^2:G_A\cap\mathcal B=\varnothing\}.
\]
This set is countable and contains the zero column,
since $0\notin\mathcal B$. Its Hausdorff and packing
dimensions are therefore both zero.
\end{proof}

\subsection{Variable shifts and affine lattices}\label{sec:affine}

\begin{proof}[Proof of Corollary~\ref{cor:pair}]
The set $\Bad(\infty)$ is Borel, since
\[
 \Bad(\infty)=
 \bigcap_{k=1}^\infty\bigcup_{N=1}^\infty
 \bigcap_{\substack{q\in\Z^n\\\norm q_\infty\ge N}}
 \{(A,b):\norm q_\infty^{n/m}
              \norm{Aq-b}_{\Z^m}>k\},
\]
where the innermost sets are open.

By Theorem~\ref{thm:main}, for every $0<s<D$,
\[
 \mathcal H^s(\Bad_b(\infty))=\infty
 \qquad(b\in[0,1)^m\setminus\{0\}).
\]
The slicing inequality \cite[Theorem~7.7]{Mattila}
gives $\dim_H\Bad(\infty)\ge m+s$.
Letting $s\uparrow D$, we obtain
$\dim_H\Bad(\infty)\ge D+m$.

On the other hand, by Dirichlet's theorem,
$\Bad_b(\infty)=\varnothing$ for $b\in\Z^m$.
Hence \eqref{eq:upper} gives
$\Bad(\infty)\subset\Sing(m,n)\times\R^m$.
Consequently,
\[
 D+m\le\dim_H\Bad(\infty)
 \le\dim_P\Bad(\infty)
 \le\dim_P\Sing(m,n)+m=D+m.
\]
\end{proof}

\begin{proof}[Proof of Corollary~\ref{cor:aff}]
Put $G=\ASL_d(\R)$, $\Gamma=\ASL_d(\Z)$, and let
$\pi:G\to X=G/\Gamma$ be the quotient map.

\smallskip
\noindent\emph{The grid correspondence.}
For $(A,b)\in M_{m,n}(\R)\times\R^m$, put
\[
 x_{A,b}=\{(Aq-b-p,q):p\in\Z^m,\ q\in\Z^n\}.
\]
We claim that
\begin{equation}\label{eq:grid-correspondence}
 x_{A,b}\in E
 \quad\Longleftrightarrow\quad
 (A,b)\in\Bad(\infty).
\end{equation}
If $(A,b)\notin\Bad(\infty)$, there exist integer
vectors $p_i,q_i$ with $Q_i:=\norm{q_i}_\infty\to\infty$
and
\[
 Q_i^{n/m}\norm{Aq_i-b-p_i}_\infty\ll1.
\]
Taking $t_i=n\log Q_i$, we obtain uniformly bounded
points
\[
 \big(e^{t_i/m}(Aq_i-b-p_i),e^{-t_i/n}q_i\big)
 \in a_{t_i}x_{A,b}.
\]
Hence $x_{A,b}\notin E$.

Conversely, if $x_{A,b}\notin E$, there exist
$t_i\to\infty$ and integer vectors $p_i,q_i$ such that
\begin{equation}\label{eq:grid-bounded}
 \norm{q_i}_\infty\ll e^{t_i/n},\qquad
 \norm{Aq_i-b-p_i}_\infty\ll e^{-t_i/m}.
\end{equation}
If $(q_i)$ is unbounded, passing to a subsequence
with $\norm{q_i}_\infty\to\infty$ gives
\[
 \norm{q_i}_\infty^{n/m}
 \norm{Aq_i-b}_{\Z^m}\ll1,
\]
so $(A,b)\notin\Bad(\infty)$.

If $(q_i)$ is bounded, then so is $(p_i)$.
Passing to a constant subsequence and letting
$i\to\infty$ gives an exact solution $Aq_0-b=p_0$.
By Dirichlet's theorem, there exist $r_i\in\Z^n$
with $\norm{r_i}_\infty\to\infty$ and
\[
 \norm{r_i}_\infty^{n/m}\norm{Ar_i}_{\Z^m}\ll1.
\]
Indeed, if the denominators supplied by Dirichlet's
theorem remain bounded, one takes multiples of a
nonzero exact homogeneous solution. Since
\[
 \norm{A(q_0+r_i)-b}_{\Z^m}=\norm{Ar_i}_{\Z^m},
 \qquad
 \norm{q_0+r_i}_\infty\asymp\norm{r_i}_\infty,
\]
we again have $(A,b)\notin\Bad(\infty)$.
This proves \eqref{eq:grid-correspondence};
see also \cite[(1.4)]{Kim}.

\smallskip
\noindent\emph{Invariance under the nonexpanding subgroup.}
Let $U,P<G$ consist, respectively, of elements of the form
\[
 u_{A,b}=
 \left(
 \begin{pmatrix}I_m&A\\0&I_n\end{pmatrix},
 \binom{-b}{0}
 \right),
 \qquad
 h=
 \left(
 \begin{pmatrix}L_{11}&0\\L_{21}&L_{22}\end{pmatrix},
 \binom{0}{w^-}
 \right).
\]
Then $\pi(u_{A,b})=x_{A,b}$ and $\dim U=mn+m$.
For every fixed $h\in P$,
\[
 a_tha_{-t}=
 \left(
 \begin{pmatrix}
 L_{11}&0\\
 e^{-\kappa t}L_{21}&L_{22}
 \end{pmatrix},
 \binom{0}{e^{-t/n}w^-}
 \right).
\]
Thus $a_tha_{-t}$ and its inverse remain in a compact
subset of $G$ for $t\ge0$. Since
$a_thx=(a_tha_{-t})(a_tx)$, applying the triangle
inequality to these affine maps and their inverses
gives, for some $C_h\ge1$,
\[
 C_h^{-1}\Delta(a_tx)-C_h
 \le\Delta(a_thx)
 \le C_h\Delta(a_tx)+C_h.
\]
It follows that
\begin{equation}\label{eq:P-invariance}
 hx\in E\quad\Longleftrightarrow\quad x\in E
 \qquad(h\in P,\ x\in X).
\end{equation}

\smallskip
\noindent\emph{Product coordinates and dimension.}
Let $\Omega\subset G$ consist of the elements $(L,w)$
whose upper-left block $L_{11}$ is invertible.
Multiplication defines a diffeomorphism
\begin{equation}\label{eq:affine-product}
 P\times U\longrightarrow\Omega,\qquad
 (h,u)\mapsto hu.
\end{equation}
Indeed, the unique factorization $(L,w)=hu_{A,b}$
is obtained by taking
\[
 A=L_{11}^{-1}L_{12},\qquad
 b=-L_{11}^{-1}w^+,\qquad
 h=(L,w)u_{A,b}^{-1}.
\]
Moreover, $\pi(\Omega)=X$: since the first $m$ rows
of $L$ have rank $m$, right multiplication by a
suitable signed permutation matrix in $\SL_d(\Z)$
makes $L_{11}$ invertible without changing the
represented point of $X$.

By \eqref{eq:grid-correspondence} and
\eqref{eq:P-invariance}, the diffeomorphism
\eqref{eq:affine-product} identifies
\begin{equation}\label{eq:escaping-product}
 \Omega\cap\pi^{-1}(E)\cong P\times\Bad(\infty).
\end{equation}
Since $\pi$ is a local diffeomorphism and
$\pi(\Omega)=X$, the sets $E$ and
$\Omega\cap\pi^{-1}(E)$ have the same Hausdorff
and packing dimensions. Taking a product with
the smooth manifold $P$ adds $\dim P$ to both
dimensions. Hence Corollary~\ref{cor:pair} gives
\[
 \dim_H E=\dim_P E
 =\dim P+D+m
 =\dim X-mn+D
 =\dim X-\frac{mn}{d},
\]
where we have used
$\dim P=\dim X-\dim U=\dim X-mn-m$.
\end{proof}

\section{Quantitative escape}\label{sec:rates}

We vary the depths and stage lengths in
Proposition~\ref{prop:iterate} to control the rates of
escape of the primal and dual trajectories.

Fix $b\notin\Z^m$. As in the proof of
Theorem~\ref{thm:main}, choose $i$ with $b_i\notin\Z$,
put $c_0=\min\{\norm{b_i}_\T,1/8\}$, and take
\[
 S_j=S:=\{\mathbf v\in\Z^d:
 \mathbf v\text{ primitive},\
 \norm{\chi_b(\mathbf v)}_\T\ge c_0\}.
\]
The initial-state and selection hypotheses are verified
as in the proof of Theorem~\ref{thm:main}, with
$B_1=0$, $t_1=mk_1$, and initial label $(0,e_i)$.

For any sequences satisfying $k_j\to\infty$ and
\eqref{eq:seq}--\eqref{eq:ratio},
Proposition~\ref{prop:iterate}, with $A=-B^T$, gives
a compact set $K\subset M_{m,n}(\R)$ with
$\dim_H K\ge D-C_*\sigma$.
By parts~(2) and (3), uniformly for $A\in K$ and
$t_j\le t<t_{j+1}$,
\begin{align}
 k_j-O(1)&\le H_A(t)
 \le10dk_j+T_j/m+O(1),\label{eq:quantdepth}\\
 \norm{v_t}&\ll e^{-k_j},\qquad
 \norm{\chi_b(v_t)}_\T\ge c_0
 \quad\text{for some }v_t\in\Lambda_t(A).
 \label{eq:quantmarked}
\end{align}
By \eqref{eq:duality},
\begin{equation}\label{eq:quantprimal}
 \frac{H_A(t)}{d-1}-O(1)
 \le H_A^\pr(t)
 \le(d-1)H_A(t)+O(1).
\end{equation}
Since $k_j\to\infty$ and $k_j+T_j=o(t_j)$, both depths
tend to infinity and are sublinear.

Moreover, by \eqref{eq:quantmarked} and \eqref{eq:obst},
there exists $c_1>0$ such that
\begin{equation}\label{eq:schedule-obstruction}
 Q^{n/m}\norm{Aq-b}_{\Z^m}
 \ge c_1e^{k_j}-\frac nm
\end{equation}
whenever $Q=\norm q_\infty$ is sufficiently large and
$t_j\le n\log Q<t_{j+1}$, uniformly for $A\in K$.

It follows from \eqref{eq:schedule-obstruction} and
Lemma~\ref{lem:duality} that
$K\subset\Bad_b(\infty)\setminus\VWA(m,n)$.
Hence \eqref{eq:upper} gives
\begin{equation}\label{eq:schedule-dimension}
 D-C_*\sigma\le\dim_H K\le\dim_P K\le D.
\end{equation}

\begin{theorem}[Arbitrarily slow escape]\label{thm:slow}
Let $b\notin\Z^m$ and let $\phi:[0,\infty)\to\R$
satisfy $\phi(t)\to\infty$.
There exists a compact set
\[
 K\subset\Bad_b(\infty)\setminus\VWA(m,n)
\]
of Hausdorff and packing dimension $D$ such that,
uniformly for $A\in K$ and all sufficiently large $t$,
\[
 \max\{H_A(t),H_A^\pr(t)\}\le\phi(t).
\]
\end{theorem}

\begin{proof}
We choose $T_j=k_j^2$, where the integer depths $k_j$
increase sufficiently slowly to ensure the desired
upper bound on $H_A(t)$ and $H_A^\pr(t)$.
By \eqref{eq:quantdepth} and \eqref{eq:quantprimal},
there exists a constant $C>0$, independent of the
choice of $(k_j)$, such that
\[
 \max\{H_A(t),H_A^\pr(t)\}\le Ck_j^2
 \qquad(t_j\le t<t_{j+1})
\]
uniformly for $A\in K$.

Since $\phi(t)\to\infty$, choose an increasing
sequence $(s_k)_{k\ge1}$ such that
\[
 \phi(t)\ge Ck^2\qquad(t\ge s_k).
\]
The idea is to remain at depth $k$ until time
$s_{k+1}$ has been reached, and only then increase
the depth to $k+1$.

More precisely, starting with a sufficiently large
integer $k_1$ and $t_1=mk_1$, define
\[
 t_{j+1}=t_j+k_j^2,\qquad
 k_{j+1}=
 \begin{cases}
 k_j+1,&t_{j+1}\ge s_{k_j+1},\\
 k_j,&t_{j+1}<s_{k_j+1}.
 \end{cases}
\]
Since $(k_j)$ is nondecreasing and integer-valued,
if $k_j\not\to\infty$, then $k_j=k$ for some fixed
integer $k$ and all sufficiently large $j$.
But then $t_{j+1}=t_j+k^2$, so eventually
$t_{j+1}\ge s_{k+1}$. By the recursive definition,
this forces $k_{j+1}=k+1$, a contradiction.
Hence $k_j\to\infty$.

Since $k_{j+1}\in\{k_j,k_j+1\}$ and $k_1\ge1$,
we have $k_j\le k_{j+1}\le2k_j$.
Taking $k_1\ge\max\{k_0,M_0\}$ also ensures
$T_j=k_j^2\ge M_0k_j$. Thus \eqref{eq:seq} holds.

Moreover, since $(k_j)$ increases only in increments
of one, every integer between $k_1$ and $k_j-1$
occurs among $k_1,\ldots,k_{j-1}$. Hence
\[
 t_j=t_1+\sum_{i<j}T_i
     =t_1+\sum_{i<j}k_i^2
     \ge t_1+\sum_{k=k_1}^{k_j-1}k^2
     \gg k_j^3
\]
for all sufficiently large $j$. Therefore,
\[
 \frac{T_j}{t_j}\ll\frac{1}{k_j}\longrightarrow0,
\]
which verifies \eqref{eq:ratio}.

Since $k_j/T_j=1/k_j\to0$,
Remark~\ref{rem:standard} gives $\sigma=0$.
By \eqref{eq:schedule-dimension}, the resulting
compact set $K$ satisfies
\[
 \dim_H K=\dim_P K=D.
\]
At the first increase of the depth, the recursive
definition gives $t_{j+1}\ge s_{k_{j+1}}$.
At every subsequent increase the same inequality
holds, and when the depth stays fixed it is preserved
because $t_{j+1}>t_j$. Since $k_j\to\infty$, the
first increase occurs after finitely many stages.
Thus $t_j\ge s_{k_j}$ for all sufficiently large $j$.
By the choice of $s_{k_j}$, for every
$t\in[t_j,t_{j+1})$ we have
\[
 \max\{H_A(t),H_A^\pr(t)\}
 \le Ck_j^2\le\phi(t)
\]
uniformly for $A\in K$.
\end{proof}

\begin{theorem}[Quantitative obstruction]\label{thm:quant}
Let $b\notin\Z^m$ and let $0<\alpha<\beta<1$.
There exist constants $c,C>0$ and a compact set
\[
 K\subset\Bad_b(\infty)\setminus\VWA(m,n)
\]
of Hausdorff and packing dimension $D$ such that,
uniformly for $A\in K$ and all sufficiently large $t$,
\[
 ct^\alpha\le H_A(t)\le Ct^\beta,
 \qquad
 ct^\alpha\le H_A^\pr(t)\le Ct^\beta.
\]
Moreover, uniformly for $A\in K$ and all $q\in\Z^n$
with $Q=\norm q_\infty$ sufficiently large,
\begin{equation}\label{eq:quant}
 Q^{n/m}\norm{Aq-b}_{\Z^m}
 \ge c\exp\bigl(c(\log Q)^\alpha\bigr).
\end{equation}
\end{theorem}

\begin{proof}
Take the sequences in \eqref{eq:powerschedule}.
By Remark~\ref{rem:powers}, they satisfy
\eqref{eq:seq}--\eqref{eq:ratio} with $\sigma=0$,
and
\[
 k_j\asymp t^\alpha,\qquad T_j\asymp t^\beta
 \qquad(t_j\le t<t_{j+1})
\]
for all sufficiently large $j$.
Thus \eqref{eq:schedule-dimension} gives
$\dim_H K=\dim_P K=D$, while
\eqref{eq:quantdepth} and \eqref{eq:quantprimal}
give the asserted depth bounds.

Taking $t=n\log Q$, we have
$k_j\asymp(\log Q)^\alpha$ for the corresponding
stage. Hence \eqref{eq:schedule-obstruction} gives
\[
 Q^{n/m}\norm{Aq-b}_{\Z^m}
 \ge c_1\exp\bigl(c_2(\log Q)^\alpha\bigr)-\frac nm
\]
for constants $c_1,c_2>0$ independent of $A$ and $q$.
This implies \eqref{eq:quant} after decreasing $c$
if necessary.
\end{proof}

\begin{corollary}[Exact power-law escape]\label{cor:power}
Let $b\notin\Z^m$ and let $0<\alpha<1$. Define
\[
 E_\alpha(b)=
 \left\{A\in\Bad_b(\infty):
 H_A(t)\asymp t^\alpha\text{ as }t\to\infty\right\}.
\]
Then
\[
 \dim_H E_\alpha(b)=\dim_P E_\alpha(b)=D.
\]
For every $A\in E_\alpha(b)$, one also has
$H_A^\pr(t)\asymp t^\alpha$.
Moreover, the subset of $E_\alpha(b)$ satisfying
\eqref{eq:quant} for some $c>0$ has Hausdorff and
packing dimension $D$, is disjoint from $\VWA(m,n)$,
and contains compact subsets of Hausdorff dimension
arbitrarily close to $D$.
\end{corollary}

\begin{proof}
Fix $M\ge M_0$ and put
\[
 k_j=(J+j)^{\alpha/(1-\alpha)},\qquad T_j=Mk_j,
\]
where $J$ is sufficiently large that \eqref{eq:seq}
holds. Summing the stage lengths gives
\[
 t_j=t_1+M\sum_{i<j}k_i
 \asymp_M j^{1/(1-\alpha)}.
\]
Since $T_j\asymp_M j^{\alpha/(1-\alpha)}$, we have
\[
 \frac{T_j}{t_j}\asymp_M j^{-1}\to0.
\]
In particular, $t_{j+1}/t_j\to1$, and hence
\[
 k_j\asymp_M t^\alpha
 \qquad(t_j\le t\le t_{j+1})
\]
for all sufficiently large $j$.

Moreover, since
\[
 \sum_{i<j}k_i=\frac{t_j-t_1}{M},
\]
we have $\sigma=1/M$. By \eqref{eq:schedule-dimension},
the resulting compact set
$K_M\subset\Bad_b(\infty)\setminus\VWA(m,n)$
satisfies
\begin{equation}\label{eq:power-dim}
 \dim_H K_M\ge D-\frac{C_*}{M},
\end{equation}
where $C_*$ is independent of $M$.

By \eqref{eq:quantdepth} and $T_j=Mk_j$,
\[
 k_j-O(1)\le H_A(t)
 \le(10d+M/m)k_j+O(1).
\]
Since $k_j\asymp_M t^\alpha$ throughout each
sufficiently late stage, we obtain
\[
 H_A(t)\asymp_M t^\alpha
\]
uniformly for $A\in K_M$. Moreover, substituting
$k_j\asymp_M t^\alpha$ with $t=n\log Q$ into
\eqref{eq:schedule-obstruction} gives
\eqref{eq:quant} with a constant that may depend
on $M$ but not on $A\in K_M$.

Let $E_\alpha^*(b)$ denote the subset of $E_\alpha(b)$
satisfying \eqref{eq:quant} for some $c>0$. Then
\[
 K_M\subset E_\alpha^*(b)
 \subset E_\alpha(b)\subset\Bad_b(\infty).
\]
Letting $M\to\infty$ in \eqref{eq:power-dim}
and using \eqref{eq:upper}, we obtain
\[
 \dim_H E_\alpha^*(b)=\dim_P E_\alpha^*(b)
 =\dim_H E_\alpha(b)=\dim_P E_\alpha(b)=D.
\]
Furthermore, given $\varepsilon>0$, choosing
$M$ sufficiently large that $C_*/M<\varepsilon$
gives a compact set $K_M\subset E_\alpha^*(b)$
with $\dim_H K_M>D-\varepsilon$.

Finally, for every $A\in E_\alpha(b)$,
\eqref{eq:quantprimal} gives
$H_A^\pr(t)\asymp t^\alpha$. Since $0<\alpha<1$,
both cusp depths are sublinear, and
Lemma~\ref{lem:duality} implies that
$A\notin\VWA(m,n)$.
\end{proof}

\section{Proof of the main construction proposition}
\label{sec:iteration}

The proof of Proposition~\ref{prop:iterate} has two
steps. We first establish a geometric replacement
proposition that produces a primitive pair of lattice
vectors independently of the admissible sets $S_j$.
We then use the selection property \eqref{eq:arithchoice}
to choose the next marked vector and iterate the
construction in the parameter space.

\subsection{The one-stage replacement proposition}

\begin{proposition}[Replacement]\label{prop:replace}
There exist constants $k_0,M_0,C>0$, depending only
on $m,n,r_0$, with the following property.
Let $(\Lambda,v)$ be a state of depth $k\ge k_0$,
and let $k\le h\le2k$ and $T\ge M_0k$.
There exists a measurable set
$\mathcal G\subset M_{n,m}(\R)$ satisfying
\[
 \mathcal G\subset\{x:\norm x\le r_0/2\},
 \qquad |\mathcal G|\ge e^{-T-Ck}.
\]
For every $x\in\mathcal G$, the following hold.
\begin{enumerate}
\item For every $0\le s\le T$,
\[
 \norm{g_su(x)v}\ll e^{-k},\qquad
 \lambda_1(g_su(x)\Lambda)\gg e^{-10dk-s/m}.
\]

\item Put $\Lambda'=g_Tu(x)\Lambda$,
$v'=g_Tu(x)v$ and $H=4(d-1)h$.
There exists $w_0\in\Lambda'$ such that $(v',w_0)$
is a primitive pair and
\[
 \begin{aligned}
 \norm{v'}&\asymp e^{-H},
 &\lambda_1(\Lambda')&\gg e^{-H},\\
 \norm{w_0^-}&\asymp e^{-2h},
 &\norm{w_0^+}&\le(r_0/8)\norm{w_0^-}.
 \end{aligned}
\]

\item For every pair of coprime integers $p,q$
with $|p|\le2$ and $1\le q\le e^{h/2}$,
there exists a correction $a_x$ (depending also on
$p,q$ and the chosen pair) with $\norm{a_x}\le r_0/4$
such that
\[
 \bigl(u(a_x)\Lambda',\,u(a_x)(pv'+qw_0)\bigr)
\]
is a state of depth $h$.
\end{enumerate}
All implied constants depend only on $m,n,r_0$.
\end{proposition}

The proof of Proposition~\ref{prop:replace} is given
in Section~\ref{sec:replace}.

\subsection{Iteration in the parameter space}

\begin{proof}[Proof of Proposition~\ref{prop:iterate}]
Choose $k_0,M_0$ sufficiently large that
Proposition~\ref{prop:replace} applies at every stage.

\medskip
\noindent\emph{Step 1. Construction of the Cantor set.}
Put $r_j=r_0e^{-\kappa t_j}$.
We inductively construct finite families $\mathcal F_j$
of pairwise disjoint closed balls of radius $r_j$
in $M_{n,m}(\R)$ satisfying the following properties:
\begin{enumerate}
\item[(i)] Each ball in $\mathcal F_{j+1}$ is contained
in a ball in $\mathcal F_j$.

\item[(ii)] The center $B$ of each ball in $\mathcal F_j$
carries a state $(L_{t_j}(B),v)$ of depth $k_j$,
where $v=g_{t_j}u(B)\mathbf v$ for some
$\mathbf v\in S_j$.

\item[(iii)] Each ball in $\mathcal F_j$ contains at least
$\exp(\kappa DT_j-C_1k_j)$ balls in $\mathcal F_{j+1}$,
where $C_1$ depends only on $m,n,r_0$.
\end{enumerate}

Set $\mathcal F_1=\{\overline B(B_1,r_1)\}$,
so that (ii) holds by the initial-state hypothesis.

Suppose $\mathcal F_j$ has been constructed and fix
a parent ball $F=\overline B(B,r_j)$ with marked state
$(\Lambda,v)$, where $\Lambda=L_{t_j}(B)$ and
$v=g_{t_j}u(B)\mathbf v$ for $\mathbf v\in S_j$.
Apply Proposition~\ref{prop:replace} with
$k=k_j$, $h=k_{j+1}$ and $T=T_j$.

Choose a maximal $4r_0e^{-\kappa T_j}$-separated
subset $\{x_1,\ldots,x_N\}$ of $\mathcal G$.
The balls of radius $4r_0e^{-\kappa T_j}$ centered
at these points cover $\mathcal G$. Thus
\[
 e^{-T_j-Ck_j}\le|\mathcal G|
 \ll Ne^{-\kappa mnT_j}.
\]
Since $\kappa mn-1=\kappa D$, we obtain
\begin{equation}\label{eq:branch}
 N\ge\exp(\kappa DT_j-C_1k_j),
\end{equation}
where $C_1$ absorbs the fixed constants.

For each selected $x$, put
$\Lambda'=g_{T_j}u(x)\Lambda$ and
$v'=g_{T_j}u(x)v$.
By Proposition~\ref{prop:replace}(2), there exists
$w_0\in\Lambda'$ such that $(v',w_0)$ is a primitive pair.
Writing
\[
 w_0=g_{T_j}u(x)g_{t_j}u(B)\mathbf u,
\]
we obtain a primitive pair $(\mathbf v,\mathbf u)$
in $\Z^d$.

By \eqref{eq:arithchoice}, there exist coprime integers
$p,q$ with $|p|\le2$, $1\le q\le e^{k_{j+1}/2}$
and
\[
 \mathbf w:=p\mathbf v+q\mathbf u\in S_{j+1}.
\]
Proposition~\ref{prop:replace}(3) supplies a correction
$a_x$ with $\norm{a_x}\le r_0/4$ such that
\[
 \bigl(u(a_x)\Lambda',\,u(a_x)(pv'+qw_0)\bigr)
\]
is a state of depth $k_{j+1}$.

Define the corresponding child center by
\begin{equation}\label{eq:center}
 B'_x=B+e^{-\kappa t_j}x
       +e^{-\kappa t_{j+1}}a_x.
\end{equation}
By \eqref{eq:conj},
\[
 g_{t_{j+1}}u(B'_x)
 =u(a_x)g_{T_j}u(x)g_{t_j}u(B).
\]
Consequently,
\[
 L_{t_{j+1}}(B'_x)=u(a_x)\Lambda',
 \qquad
 g_{t_{j+1}}u(B'_x)\mathbf w
 =u(a_x)(pv'+qw_0),
\]
which verifies (ii) at the child center.

Since $\norm x\le r_0/2$ and $\norm{a_x}\le r_0/4$,
\eqref{eq:center} gives
\[
 \norm{B'_x-B}\le r_j/2+r_{j+1}/4.
\]
Taking $k_0$ sufficiently large ensures
$r_{j+1}/r_j=e^{-\kappa T_j}\le2/5$. Hence
\[
 \norm{B'_x-B}+r_{j+1}
 \le r_j/2+(5/4)r_{j+1}\le r_j,
\]
so $\overline B(B'_x,r_{j+1})\subset F$.

For distinct selected points $x,x'$, recall that
$\norm{x-x'}\ge4r_0e^{-\kappa T_j}$.
Thus, by \eqref{eq:center},
\begin{align*}
 \norm{B'_x-B'_{x'}}
 &\ge e^{-\kappa t_j}\norm{x-x'}
 -e^{-\kappa t_{j+1}}\norm{a_x-a_{x'}}\\
 &\ge4r_{j+1}-r_{j+1}/2\\
 &=\tfrac72r_{j+1}>2r_{j+1}.
\end{align*}
Thus the child balls of each parent are pairwise
disjoint. Children of distinct parents are disjoint
by containment.

Repeating this construction for every parent in
$\mathcal F_j$ defines $\mathcal F_{j+1}$.
Properties (i)--(iii) follow from the preceding
estimates and \eqref{eq:branch}.
Since the sets $\bigcup_{F\in\mathcal F_j}F$ are
nonempty, compact, and nested, their intersection
\begin{equation}\label{eq:cantor-set}
 K=\bigcap_{j\ge1}\bigcup_{F\in\mathcal F_j}F
\end{equation}
is nonempty and compact.

\medskip
\noindent\emph{Step 2. Orbit estimates on the Cantor set.}
Fix $\widetilde B\in K$ and $j\ge1$.
Let $B$ and $B'_x$ be the centers of the balls
containing $\widetilde B$ at levels $j$ and $j+1$,
respectively, where $x$ is the selected parameter
and $a_x$ is the corresponding correction.

Since $\norm{\widetilde B-B'_x}\le r_{j+1}$,
\eqref{eq:center} gives
\[
 \norm{\widetilde B-B-e^{-\kappa t_j}x}
 \le r_{j+1}+e^{-\kappa t_{j+1}}\norm{a_x}
 \le\tfrac54r_{j+1}.
\]
For $t\in[t_j,t_{j+1}]$, put
\[
 z_t=e^{\kappa t}
       (\widetilde B-B-e^{-\kappa t_j}x).
\]
By the preceding estimate,
\[
 \norm{z_t}
 \le\tfrac54e^{\kappa t}r_{j+1}
 =\tfrac54r_0e^{-\kappa(t_{j+1}-t)}
 \le\tfrac54r_0.
\]
Since
\[
 \widetilde B=B+e^{-\kappa t_j}x+e^{-\kappa t}z_t,
\]
the conjugation identity \eqref{eq:conj} gives
\[
 g_tu(\widetilde B)
 =u(z_t)g_{t-t_j}u(x)g_{t_j}u(B).
\]
Consequently,
\begin{equation}\label{eq:orbit-comparison}
 L_t(\widetilde B)
 =u(z_t)g_{t-t_j}u(x)L_{t_j}(B).
\end{equation}

Let $v=g_{t_j}u(B)\mathbf v$ be the parent marked
vector, with $\mathbf v\in S_j$. The vector
\[
 \widetilde v_t
 =u(z_t)g_{t-t_j}u(x)v
 =g_tu(\widetilde B)\mathbf v
\]
has the same integer label $\mathbf v$.

Since $u(z_t)$ and its inverse are uniformly bounded,
Proposition~\ref{prop:replace}(1) gives
$\norm{\widetilde v_t}\ll e^{-k_j}$, proving part~(2).
The same proposition and \eqref{eq:orbit-comparison}
give
\[
 e^{-10dk_j-(t-t_j)/m}
 \ll\lambda_1(L_t(\widetilde B))
 \le\norm{\widetilde v_t}\ll e^{-k_j}.
\]
Taking negative logarithms yields
\[
 k_j-O(1)\le-\log\lambda_1(L_t(\widetilde B))
 \le10dk_j+T_j/m+O(1),
\]
with constants independent of $j,t,\widetilde B$.
This proves part~(3).

\medskip
\noindent\emph{Step 3. Hausdorff dimension.}
Assign mass one to the initial ball and recursively
distribute the mass of each ball equally among its
children. Since the construction is nested, the balls
at each level are pairwise disjoint, and $r_j\to0$,
these assignments uniquely determine a Borel
probability measure $\mu$ supported on $K$.

By \eqref{eq:branch}, for every $F\in\mathcal F_j$,
\begin{equation}\label{eq:mass}
 \mu(F)
 \le\prod_{i<j}e^{-\kappa DT_i+C_1k_i}
 =\exp\left(
 -\kappa D(t_j-t_1)+C_1\sum_{i<j}k_i
 \right).
\end{equation}

Suppose $D-C_1\sigma/\kappa>0$ and fix
$0<s<D-C_1\sigma/\kappa$.
By the definition of $\sigma$ and \eqref{eq:ratio},
\[
 \sum_{i<j}k_i\le(\sigma+o(1))t_j,
 \qquad t_{j+1}=(1+o(1))t_j.
\]
Substituting these estimates into \eqref{eq:mass},
we obtain
\[
 \log\mu(F)
 \le-(\kappa D-C_1\sigma-o(1))t_j.
\]
Since $\kappa s<\kappa D-C_1\sigma$ and
$t_{j+1}/t_j\to1$, it follows that
\[
 \log\mu(F)\le-\kappa s t_{j+1}
\]
for all sufficiently large $j$, uniformly for
$F\in\mathcal F_j$. Exponentiating and using
$r_{j+1}=r_0e^{-\kappa t_{j+1}}$, we obtain
\[
 \mu(F)\le e^{-\kappa s t_{j+1}}
 =r_0^{-s}r_{j+1}^s\ll_s r_{j+1}^s.
\]

Fix $z\in M_{n,m}(\R)$ and a sufficiently small $r>0$,
and choose $j$ such that $r_{j+1}\le r<r_j$.
If $F=\overline B(B,r_j)\in\mathcal F_j$ intersects
$B(z,r)$, then $\norm{B-z}\le r_j+r<2r_j$.
Consequently, $F\subset B(z,3r_j)$.

Since the balls in $\mathcal F_j$ are pairwise disjoint
and have radius $r_j$, comparing their volumes with
that of $B(z,3r_j)$ shows that at most $3^{mn}$
of them can intersect $B(z,r)$. Since $\mu$ is
supported on $K$, we obtain
\[
 \mu(B(z,r))
 \le\sum_{\substack{F\in\mathcal F_j\\
              F\cap B(z,r)\ne\varnothing}}\mu(F)
 \ll_s r_{j+1}^s\le r^s.
\]
By the mass distribution principle
\cite[Theorem~8.8]{Mattila}, the estimate
$\mu(B(z,r))\ll r^s$ implies that $\dim_H K\ge s$.
Letting $s\uparrow D-C_1\sigma/\kappa$, we obtain
\[
 \dim_H K\ge D-C_1\sigma/\kappa.
\]
If $D-C_1\sigma/\kappa\le0$, the same inequality
follows from the nonemptiness of $K$.
This proves part~(1) with $C_*=C_1/\kappa$.
\end{proof}

\section{Proof of the replacement proposition}\label{sec:replace}
We prove Proposition~\ref{prop:replace} in three steps.
First, we construct a tube of parameters for which
the marked vector remains short throughout the stage.
Next, we apply effective equidistribution in the
quotient by the marked line to obtain a short primitive
quotient vector. Finally, we lift this vector to the
original lattice and show how to construct and correct
a successor. The quantitative equidistribution estimate
used in the second step is proved in
Appendix~\ref{app:target}.

\subsection{Keeping the marked vector short}

Fix a state $(\Lambda,v)$ and parameters $k,h,T$ as in
Proposition~\ref{prop:replace}. We first construct a
parameter tube of volume $e^{-T+O(k)}$ on which
the estimates in part~(1) hold.

Put $r=\norm v$. Since $v\in E^-$, an orthogonal
change of coordinates in $E^-$ allows us to assume
that $v=re_d$. Indeed, for $Q\in O(m)$ and
$O=\diag(I_n,Q)$, we have
\[
 Og_t=g_tO,\qquad Ou(x)O^{-1}=u(xQ^{-1}).
\]
This change of coordinates preserves unimodularity
(in the covolume-one sense), successive minima,
primitivity, parameter norms, and Lebesgue measure.

Set
\begin{equation}\label{eq:params}
 \ell=d-1,\qquad H=4\ell h,\qquad
 \delta=r^{-1}e^{-T/n-H}.
\end{equation}
Since $v=re_d$, we have
\[
 g_su(x)v
 =\bigl(re^{s/n}xe_m,re^{-s/m}e_m\bigr).
\]
If $\norm{xe_m}\asymp\delta$, then by \eqref{eq:params}
the norm of the expanding component satisfies
\[
 re^{s/n}\norm{xe_m}
 \ll re^{s/n}\delta
 =e^{-(T-s)/n-H}
 \le e^{-H}
 \qquad(0\le s\le T).
\]
We therefore restrict the last column of $x$ to have
norm comparable to $\delta$, while allowing the other
columns to vary within fixed small boxes. The following parametrization is chosen to simplify
the induced dynamics on the quotient lattice.

\begin{lemma}[Tube parametrization]\label{lem:tube}
Let $a\in[1,2]$, and let
\[
 \theta\in\R^{n-1},\qquad
 X\in M_{1,m-1}(\R),\qquad
 Y\in M_{n-1,m-1}(\R)
\]
range over sufficiently small fixed boxes centered at
the origin. Define
\begin{equation}\label{eq:tube}
 x=
 \begin{pmatrix}
 X & a\delta\\
 Y+\theta X & a\delta\theta
 \end{pmatrix},
\end{equation}
where blocks of size zero are omitted.

This parametrization is injective and has absolute
Jacobian determinant $a^{n-1}\delta^n$. Its image
$\mathcal T$ satisfies
\begin{equation}\label{eq:tubevolume}
 |\mathcal T|\asymp\delta^n=e^{-T+O(k)}.
\end{equation}
Moreover, for every $x\in\mathcal T$, we have
$\norm x\le r_0/2$ and, uniformly for $0\le s\le T$,
\begin{equation}\label{eq:interval}
 \norm{g_su(x)v}\ll e^{-k},
 \qquad
 \lambda_1(g_su(x)\Lambda)\gg e^{-10dk-s/m}.
\end{equation}
Finally, putting $\Lambda'=g_Tu(x)\Lambda$ and
$v'=g_Tu(x)v$, we have
\begin{equation}\label{eq:old}
 v'=(ae^{-H},ae^{-H}\theta,0,re^{-T/m}),
 \qquad \norm{v'}\asymp e^{-H}.
\end{equation}
\end{lemma}

\begin{proof}
The last column of $x$ uniquely determines $a$ and
$\theta$. Once these parameters are fixed, the remaining
columns uniquely determine $X$ and $Y$. Hence the
parametrization is injective.

Ordering the parameters as $(a,\theta,X,Y)$ and
the last column of $x$ first, the Jacobian matrix
is block triangular. Its diagonal blocks are the
Jacobians of the maps
\[
 (a,\theta)\mapsto(a\delta,a\delta\theta),
 \qquad
 (X,Y)\mapsto(X,Y+\theta X).
\]
The first map has Jacobian matrix
\[
 \begin{pmatrix}
 \delta & 0\\
 \delta\theta & a\delta I_{n-1}
 \end{pmatrix},
\]
while the second is a shear with determinant one.
Thus the absolute Jacobian determinant of the
parametrization is $a^{n-1}\delta^n$.

Since $a\in[1,2]$ and the parameter boxes are fixed,
integration of the Jacobian gives
\[
 |\mathcal T|\asymp\delta^n
 =r^{-n}e^{-T-nH}
 =e^{-T+O(k)}.
\]
Here the last equality follows from
$e^{-3k}\le r\le e^{-k}$ and $H=4\ell h\le8\ell k$,
which imply $-n\log r-nH=O(k)$.

By \eqref{eq:state}, \eqref{eq:params} and
$T\ge M_0k$, we have
\[
 \delta\le e^{3k-T/n}
 \le e^{-(M_0/n-3)k}.
\]
Taking $M_0>3n$ ensures that $\delta\to0$ as
$k\to\infty$. Thus, by \eqref{eq:tube}, choosing
the parameter boxes sufficiently small and taking
$k_0$ sufficiently large ensures that
$\norm x\le r_0/2$ for every $x\in\mathcal T$.

Next, by \eqref{eq:tube} and \eqref{eq:params},
for every $0\le s\le T$,
\[
 g_su(x)v=
 \bigl(ae^{-(T-s)/n-H},
       ae^{-(T-s)/n-H}\theta,
       0,re^{-s/m}\bigr).
\]
Since $a$ and $\theta$ are uniformly bounded,
$H=4\ell h\ge k$, and $r\le e^{-k}$, we obtain
\[
 \norm{g_su(x)v}
 \ll e^{-(T-s)/n-H}+re^{-s/m}
 \le e^{-H}+r
 \ll e^{-k}
\]
uniformly for $0\le s\le T$.

Taking $s=T$ gives the expression for $v'$ in
\eqref{eq:old}. Since $a\in[1,2]$ and $\theta$
is uniformly bounded, the expanding component
of $v'$ has norm comparable to $e^{-H}$.
Moreover, since $H\le8\ell k$ and $T\ge M_0k$,
choosing $M_0\ge8m\ell$ ensures that $T/m\ge H$.
Consequently,
\[
 re^{-T/m}\le e^{-H},
\]
and hence $\norm{v'}\asymp e^{-H}$.

Finally, since $\norm x\le r_0/2$, the operator
norm of $u(-x)$ is uniformly bounded. Therefore,
\[
 \norm{(g_su(x))^{-1}}_{\mathrm{op}}
 =\norm{u(-x)g_{-s}}_{\mathrm{op}}
 \le\norm{u(-x)}_{\mathrm{op}}
     \norm{g_{-s}}_{\mathrm{op}}
 \ll e^{s/m}.
\]
Using the lower bound on $\lambda_1(\Lambda)$
in \eqref{eq:state}, we obtain
\[
 \lambda_1(g_su(x)\Lambda)
 \ge
 \frac{\lambda_1(\Lambda)}
      {\norm{(g_su(x))^{-1}}_{\mathrm{op}}}
 \gg e^{-10dk-s/m},
\]
as required.
\end{proof}

\subsection{Dynamics in the quotient by the marked line}

We identify the quotients by the initial and endpoint
marked lines with $\R^\ell$ and compute the induced
dynamics.

Write vectors in $\R^d$ as $(z_1,z_2,y,\tau)$, where
$z_1,\tau\in\R$, $z_2\in\R^{n-1}$ and
$y\in\R^{m-1}$. Define the orthogonal projection
in reordered coordinates by
\[
 P(z_1,z_2,y,\tau)=(z_2,z_1,y).
\]
Since $\ker P=\R v$, the map $P$ identifies
$\R^d/\R v$ with $\R^\ell$.
Put $\Gamma=P\Lambda$. Since $v=re_d$ is primitive,
Lemma~\ref{lem:projection} gives
\[
 \covol(\Gamma)=r^{-1}.
\]

To work with unimodular lattices in the quotient,
we associate to every full-rank lattice
$\Delta\subset\R^\ell$ its normalization
\[
 \overline\Delta=\covol(\Delta)^{-1/\ell}\Delta.
\]

\begin{lemma}[Quotient identity]\label{lem:quotient}
Let $x\in\mathcal T$ be given by \eqref{eq:tube}, and put
\[
 \Lambda'=g_Tu(x)\Lambda,\qquad
 v'=g_Tu(x)v,\qquad
 \rho=re^{H-T/m}.
\]
Define linear maps $F:\R^d\to\R^\ell$ and
$R:\R^\ell\to\R^d$ by
\begin{align}
 F(z_1,z_2,y,\tau)
   &=(z_2-\theta z_1,\rho z_1-a\tau,y),
   \label{eq:F}\\
 R(z,s,y)&=(0,z,y,-s/a).\notag
\end{align}
Then
\[
 \ker F=\R v',\qquad FR=I_\ell,
 \qquad
 \max\{\norm F_{\mathrm{op}},\norm R_{\mathrm{op}}\}\ll1.
\]
The lattice $\Gamma'=F\Lambda'$ has covolume $e^H$
and satisfies
\begin{equation}\label{eq:quotient}
 \overline\Gamma'=D_0G_Tu_*\overline\Gamma,
\end{equation}
where
\[
\begin{gathered}
 u_*=
 \begin{pmatrix}
 I_{n-1}&-\theta&Y\\
 0&1&X\\
 0&0&I_{m-1}
 \end{pmatrix},\\[3pt]
 G_t=\diag\bigl(e^{t/n}I_{n-1},
 e^{(1/n-1/m)t},e^{-t/m}I_{m-1}\bigr),\\[3pt]
 D_0=(re^H)^{-1/\ell}
 \diag\bigl(I_{n-1},re^H,I_{m-1}\bigr).
\end{gathered}
\]
As $(\theta,X,Y)$ vary over their parameter boxes,
$u_*$ ranges over a fixed neighborhood of the identity
in the expanding horospherical subgroup of $G_t$.
In these coordinates, Haar measure is proportional
to Lebesgue measure.

Let $E_*$ denote the lowest-weight subspace of $G_t$.
Then $R(E_*)\subset E^-$ and
\[
 \frac12\norm z\le\norm{Rz}\le\norm z
 \qquad(z\in E_*).
\]
Finally, for some constant $C>0$,
\begin{equation}\label{eq:quotbounds}
 \lambda_1(\overline\Gamma)\ge e^{-Ck},
 \qquad
 \max\{\norm{D_0}_{\mathrm{op}},
       \norm{D_0^{-1}}_{\mathrm{op}}\}\le e^{Ck}.
\end{equation}
\end{lemma}

\begin{proof}
By \eqref{eq:old},
\[
 v'=e^{-H}(a,a\theta,0,\rho),
 \qquad 0<\rho\le1.
\]
From the definition of $F$, we have
$F(z_1,z_2,y,\tau)=0$ if and only if
\[
 z_2=\theta z_1,\qquad y=0,\qquad
 \tau=\rho z_1/a.
\]
Thus $\ker F=\R v'$. Direct substitution also gives
$FR=I_\ell$. Since $a\in[1,2]$, $\rho\le1$, and
$\theta$ is uniformly bounded, the operator norms
of $F$ and $R$ are uniformly bounded.

By \eqref{eq:tube},
\[
 g_Tu(x)(z_1,z_2,y,\tau)
 =
 \begin{pmatrix}
 e^{T/n}(z_1+Xy+a\delta\tau)\\
 e^{T/n}(z_2+(Y+\theta X)y+a\delta\theta\tau)\\
 e^{-T/m}y\\
 e^{-T/m}\tau
 \end{pmatrix}.
\]
Applying $F$ and using the identity
$\rho e^{T/n}\delta=e^{-T/m}$, which follows from
the definitions of $\rho$ and $\delta$, we obtain
\begin{equation}\label{eq:coordinate}
 Fg_Tu(x)(z_1,z_2,y,\tau)=
 \begin{pmatrix}
 e^{T/n}(z_2-\theta z_1+Yy)\\
 re^{H+(1/n-1/m)T}(z_1+Xy)\\
 e^{-T/m}y
 \end{pmatrix}.
\end{equation}
Putting $C_r=\diag(I_{n-1},re^H,I_{m-1})$, we can
therefore write
\[
 Fg_Tu(x)=C_rG_Tu_*P.
\]
Since $\Gamma=P\Lambda$ and
$\Gamma'=Fg_Tu(x)\Lambda$, it follows that
\[
 \Gamma'=C_rG_Tu_*\Gamma.
\]
Using $\det G_T=\det u_*=1$, $\det C_r=re^H$,
and $\covol(\Gamma)=r^{-1}$, we obtain
\[
 \covol(\Gamma')=re^H\covol(\Gamma)=e^H.
\]
Consequently,
\[
 \overline\Gamma'
 =e^{-H/\ell}C_rG_Tu_*\Gamma
 =(re^H)^{-1/\ell}C_rG_Tu_*\overline\Gamma
 =D_0G_Tu_*\overline\Gamma,
\]
which proves \eqref{eq:quotient}.

The weights of $G_t$ satisfy
\[
 \frac1n>\frac1n-\frac1m>-\frac1m.
\]
Since $d\ge3$, at least two distinct weights occur,
even when one of the outer blocks is absent. Hence
$G_t$ is nontrivial in all cases under consideration.

If $\lambda_i$ and $\lambda_j$ are the weights of
the $i$th and $j$th coordinate blocks, respectively,
conjugation by $G_t$ multiplies the $(i,j)$-block
by $e^{(\lambda_i-\lambda_j)t}$. Since the weights
are strictly decreasing, the expanding horospherical
subgroup consists precisely of the matrices $u_*$
with arbitrary parameters $(\theta,X,Y)$, omitting
blocks of size zero.

In these coordinates, left multiplication by a fixed
element with parameters $(\theta_0,X_0,Y_0)$ is given by
\[
 (\theta,X,Y)\mapsto
 (\theta_0+\theta,X_0+X,Y_0+Y-\theta_0X).
\]
Since this map has Jacobian determinant one, Haar
measure is proportional to Lebesgue measure in these
coordinates. Moreover, the fixed parameter boxes
determine a fixed neighborhood of the identity in
the expanding horospherical subgroup.
If $m\ge2$, then
$E_*=\{(0,0,y):y\in\R^{m-1}\}$, and
\[
 R(0,0,y)=(0,0,y,0).
\]
If $m=1$, then
$E_*=\{(0,s,0):s\in\R\}$, and
\[
 R(0,s,0)=(0,0,0,-s/a).
\]
Since $a\in[1,2]$, in both cases we have
\[
 R(E_*)\subset E^-,
 \qquad
 \frac12\norm z\le\norm{Rz}\le\norm z
 \qquad(z\in E_*).
\]

By Lemma~\ref{lem:projection} and the definition
of $\overline\Gamma$,
\[
 \lambda_1(\overline\Gamma)
 =r^{1/\ell}\lambda_1(\Gamma)
 \gg r^{1/\ell-1}\lambda_1(\Lambda)^2.
\]
Since $r\le1$ and $\ell\ge2$, we have
$r^{1/\ell-1}\ge1$. Thus \eqref{eq:state} gives
\[
 \lambda_1(\overline\Gamma)
 \gg\lambda_1(\Lambda)^2
 \ge e^{-20dk}.
\]

Finally, since $e^{-3k}\le r\le e^{-k}$ and
$H\le8\ell k$, we have
\[
 e^{-3k}\le re^H\le e^{8\ell k}.
\]
The diagonal entries of $D_0$ are either
$(re^H)^{-1/\ell}$ or $(re^H)^{1-1/\ell}$.
Consequently, for some constant $C>0$,
\[
 \max\{\norm{D_0}_{\mathrm{op}},
       \norm{D_0^{-1}}_{\mathrm{op}}\}\le e^{Ck}.
\]
Increasing $C$ if necessary proves \eqref{eq:quotbounds}.
\end{proof}
\subsection{A quotient target and a primitive successor}

We use effective equidistribution along the expanding
horospherical subgroup identified in
Lemma~\ref{lem:quotient}. Write
$X_\ell=\SL_\ell(\R)/\SL_\ell(\Z)$, and denote Haar
measure on the expanding subgroup by $|\cdot|$.

\begin{lemma}[Quantitative target estimate]\label{lem:target}
Fix a nontrivial diagonal flow $G_t$ in $\SL_\ell(\R)$,
its full expanding horospherical subgroup $U$,
a relatively compact measurable identity neighborhood
$V\subset U$,
an open identity neighborhood $W\subset\SL_\ell(\R)$,
and $C_0>0$.
There exist $M,C>0$ such that, whenever $k\ge1$,
$T\ge Mk$, $\Gamma\in X_\ell$, and
$D_0,A_0\in\SL_\ell(\R)$ satisfy
\[
 \lambda_1(\Gamma)\ge e^{-C_0k},\qquad
 \max\{\norm{D_0},\norm{D_0^{-1}},
       \norm{A_0},\norm{A_0^{-1}}\}\le e^{C_0k},
\]
we have
\begin{equation}\label{eq:target}
 |\{u\in V:D_0G_Tu\Gamma\in WA_0\Z^\ell\}|
 \ge e^{-Ck}.
\end{equation}
\end{lemma}

The proof, given in Appendix~\ref{app:target}, is based
on effective equidistribution
\cite[Theorem~2.5]{KM20}.

\begin{lemma}[A short primitive pair]\label{lem:pair}
There exists a measurable subset $\mathcal G\subset\mathcal T$
with
\begin{equation}\label{eq:volume}
 |\mathcal G|\ge e^{-T-Ck}
\end{equation}
such that for every $x\in\mathcal G$ there exists
$w_0\in\Lambda'$ satisfying
\begin{align}
 &(v',w_0)\text{ is a primitive pair},\label{eq:pair1}\\
 &\norm{w_0^-}\asymp e^{-2h},\qquad
 \norm{w_0^+}\le\frac{r_0}{8}\norm{w_0^-},
 \label{eq:pair2}\\
 &\lambda_1(\Lambda')\gg e^{-H}.
 \label{eq:pair3}
\end{align}
\end{lemma}

\begin{proof}
By \eqref{eq:old}, the endpoint marked vector $v'$
has length comparable to $e^{-H}$. Since $H=4\ell h$,
this is negligible compared with the desired
successor length $e^{-2h}$. Moreover, since
$\Gamma'=e^{4h}\overline\Gamma'$, we seek a primitive
vector in $\overline\Gamma'$ of length comparable
to $e^{-6h}$ and pointing approximately in the
lowest-weight subspace $E_*$.

Put
\[
 A_h=\diag\bigl(e^{6h/(\ell-1)}I_{\ell-1},e^{-6h}\bigr),
 \qquad
 W=\{L\in\SL_\ell(\R):\norm{L-I}_{\mathrm{op}}<\eta\},
\]
where $\eta=r_0/100$.
For every $L\in W$, the vector $e^{-6h}Le_\ell$
is primitive in $LA_h\Z^\ell$. Since $L$ and $L^{-1}$
are uniformly bounded and
$\lambda_1(A_h\Z^\ell)=e^{-6h}$, we have
\[
 \norm{e^{-6h}Le_\ell}
 \asymp\lambda_1(LA_h\Z^\ell)\asymp e^{-6h}.
\]

Let $V$ be the fixed neighborhood of the identity
in the expanding horospherical subgroup of $G_t$
determined by the parameter boxes in
Lemma~\ref{lem:quotient}. Since $h\le2k$ and $\ell\ge2$,
\[
 \max\{\norm{A_h}_{\mathrm{op}},
       \norm{A_h^{-1}}_{\mathrm{op}}\}
 =e^{6h}\le e^{12k}.
\]
Together with \eqref{eq:quotbounds}, this verifies
the bounds in Lemma~\ref{lem:target} with a fixed
$C_0$. Choose $M_0$ at least as large as the constant
$M$ in that lemma. Since $T\ge M_0k$, we obtain
\[
 |\{u_*\in V:
 D_0G_Tu_*\overline\Gamma\in WA_h\Z^\ell\}|
 \ge e^{-Ck},
\]
where $|\cdot|$ denotes Haar measure on the expanding
horospherical subgroup of $G_t$.

By Lemma~\ref{lem:quotient}, Haar measure is
proportional to Lebesgue measure in the coordinates
$(\theta,X,Y)$. Let $\mathcal V$ be the set of
parameters $(\theta,X,Y)$ in the prescribed boxes
for which
\[
 \overline\Gamma'
 =D_0G_Tu_*\overline\Gamma\in WA_h\Z^\ell.
\]
After increasing $C$ if necessary, we have
$|\mathcal V|\ge e^{-Ck}$, where $|\mathcal V|$
denotes Lebesgue measure.

Since the right-hand side of \eqref{eq:quotient}
is independent of $a$, the target condition holds
for every $(a,\theta,X,Y)\in[1,2]\times\mathcal V$.
Let $\mathcal G\subset\mathcal T$ be the image of
this set under the parametrization \eqref{eq:tube}.
The target $WA_h\Z^\ell$ is open in $X_\ell$, so
$\mathcal V$ is Borel by continuity of the orbit map.
Since $\mathcal V$ is Borel and the parametrization
\eqref{eq:tube} is a smooth embedding, its image
$\mathcal G$ of $[1,2]\times\mathcal V$ is also Borel.
By Lemma~\ref{lem:tube},
\[
 |\mathcal G|
 =\delta^n|\mathcal V|\int_1^2 a^{n-1}\,da
 \gg\delta^n e^{-Ck}.
\]
Since $\delta^n=e^{-T+O(k)}$, this proves
\eqref{eq:volume} after increasing $C$ if necessary.

Fix $x\in\mathcal G$. Since $\covol(\Gamma')=e^H$
and $H=4\ell h$, the definition of the unimodular
normalization gives
\[
 \Gamma'=e^{H/\ell}\overline\Gamma'
        =e^{4h}\overline\Gamma'.
\]
By the definition of $\mathcal G$, there exists
$L\in W$ such that $\overline\Gamma'=LA_h\Z^\ell$.
Thus
\[
 \gamma=e^{4h}LA_he_\ell=e^{-2h}Le_\ell
\]
is a primitive vector in $\Gamma'$ satisfying
\begin{equation}\label{eq:gamma}
 \norm\gamma\asymp\lambda_1(\Gamma')\asymp e^{-2h}.
\end{equation}

Since $F\Lambda'=\Gamma'$, choose a lift
$\widetilde w\in\Lambda'$ of $\gamma$, so that
$F\widetilde w=\gamma$. As $FR=I_\ell$, we have
\[
 F(\widetilde w-R\gamma)=0.
\]
Since $\ker F=\R v'$, it follows that
$\widetilde w-R\gamma=\xi v'$ for some $\xi\in\R$.
Choose an integer $j_0$ with $|\xi-j_0|\le1/2$
and put $w_0=\widetilde w-j_0v'$. Then
$w_0\in\Lambda'$, $Fw_0=\gamma$, and
\begin{equation}\label{eq:lift}
 \norm{w_0-R\gamma}
 =|\xi-j_0|\norm{v'}
 \le\tfrac12\norm{v'}
 \ll e^{-H}.
\end{equation}
Since $v'$ is primitive and $\ker F=\R v'$,
the map $F$ induces an isomorphism
$\Lambda'/\Z v'\cong\Gamma'$.
The primitivity of $\gamma$ in $\Gamma'$ therefore
implies that $(v',w_0)$ extends to a basis of
$\Lambda'$, proving \eqref{eq:pair1}.

Since $e_\ell$ belongs to the lowest-weight subspace
$E_*$ of $G_t$, Lemma~\ref{lem:quotient} gives
\[
 Re_\ell\in E^-,\qquad
 \tfrac12\le\norm{Re_\ell}\le1.
\]
Moreover, the definition of $R$ and $a\in[1,2]$
give $\norm R_{\mathrm{op}}\le1$.
Since $\gamma=e^{-2h}Le_\ell$, we obtain
\[
 \norm{R\gamma-e^{-2h}Re_\ell}
 \le e^{-2h}\norm R_{\mathrm{op}}
              \norm{L-I}_{\mathrm{op}}
 \le\eta e^{-2h}.
\]
Combining this estimate with \eqref{eq:lift}
and using $H=4\ell h\ge8h$, we obtain,
after increasing $k_0$ if necessary,
\[
 \norm{w_0-e^{-2h}Re_\ell}
 \le\eta e^{-2h}+O(e^{-H})
 \le2\eta e^{-2h}.
\]
Since $Re_\ell\in E^-$ and
$1/2\le\norm{Re_\ell}\le1$, it follows that
\[
 \begin{aligned}
 (1/2-2\eta)e^{-2h}
 &\le\norm{w_0^-}\le(1+2\eta)e^{-2h},\\
 \norm{w_0^+}&\le2\eta e^{-2h}.
 \end{aligned}
\]
As $\eta=r_0/100$ and $r_0<1/10$, we have
\[
 \norm{w_0^-}\asymp e^{-2h},
 \qquad
 \frac{\norm{w_0^+}}{\norm{w_0^-}}
 \le\frac{2\eta}{1/2-2\eta}
 \le\frac{r_0}{8},
\]
proving \eqref{eq:pair2}.

Finally, let $w\in\Lambda'\setminus\{0\}$.
If $Fw=0$, then $w$ is a nonzero integer multiple
of $v'$, so $\norm w\ge\norm{v'}$.
If $Fw\ne0$, then $Fw$ is a nonzero vector in
$\Gamma'$, and hence
\[
 \norm F_{\mathrm{op}}\norm w
 \ge\norm{Fw}\ge\lambda_1(\Gamma').
\]
Taking the minimum over all nonzero $w\in\Lambda'$
and using \eqref{eq:old}, \eqref{eq:gamma}, and
the uniform bound on $\norm F_{\mathrm{op}}$,
we obtain
\[
 \lambda_1(\Lambda')
 \ge\min\left\{
 \norm{v'},\frac{\lambda_1(\Gamma')}{\norm F_{\mathrm{op}}}
 \right\}
 \gg\min\{e^{-H},e^{-2h}\}
 =e^{-H}.
\]
This proves \eqref{eq:pair3}.
\end{proof}

\begin{lemma}[Endpoint correction]\label{lem:correct}
Let $(v',w_0)$ be a primitive pair as in
Lemma~\ref{lem:pair}, and put $w=pv'+qw_0$, where
$p,q\in\Z$ satisfy
\[
 |p|\le2,\qquad 1\le q\le e^{h/2},
 \qquad \gcd(p,q)=1.
\]
Then there exists $a_x\in M_{n,m}(\R)$ with
$\norm{a_x}\le r_0/4$ such that
\[
 (u(a_x)\Lambda',u(a_x)w)
\]
is a state of depth $h$.
\end{lemma}

\begin{proof}
Since $(v',w_0)$ extends to a basis of $\Lambda'$
and $\gcd(p,q)=1$, the vector $w$ is primitive
in $\Lambda'$.

Since $w^-=pv'^-+qw_0^-$, \eqref{eq:old} and
$|p|\le2$ give
\[
 \bigl|\norm{w^-}-q\norm{w_0^-}\bigr|
 \le\norm{w^--qw_0^-}
 =|p|\norm{v'^-}
 \ll e^{-H}.
\]
By \eqref{eq:pair2}, $\norm{w_0^-}\asymp e^{-2h}$.
Since $q\ge1$ and $H\ge8h$, the error term is
negligible compared to $qe^{-2h}$ for sufficiently
large $k_0$. Consequently,
\[
 \norm{w^-}\asymp qe^{-2h}.
\]

Similarly, by \eqref{eq:pair2} and
$\norm{v'}\ll e^{-H}$,
\[
 \begin{aligned}
 \norm{w^+}
 &\le |p|\norm{v'^+}+q\norm{w_0^+}\\
 &\le \frac{r_0}{8}q\norm{w_0^-}+O(e^{-H})\\
 &\le \frac{r_0}{8}\norm{w^-}+O(e^{-H}),
 \end{aligned}
\]
where the last inequality follows from the preceding
estimate on $\norm{w^--qw_0^-}$.
Since $e^{-H}\ll e^{-6h}\norm{w^-}$, increasing
$k_0$ if necessary yields
\[
 \norm{w^+}\le\frac{r_0}{4}\norm{w^-}.
\]

Define
\begin{equation}\label{eq:correction}
 a_x=-\frac{w^+(w^-)^T}{\norm{w^-}^2}.
\end{equation}
Since $a_xw^-=-w^+$, we have
\[
 u(a_x)w=(w^++a_xw^-,w^-)=(0,w^-)\in E^-.
\]
Moreover, by the formula for the Frobenius norm
of a rank-one matrix,
\[
 \norm{a_x}
 =\frac{\norm{w^+}}{\norm{w^-}}
 \le\frac{r_0}{4}.
\]
Since $\norm{w^-}\asymp qe^{-2h}$ and
$1\le q\le e^{h/2}$, we obtain
\[
 e^{-2h}\ll\norm{u(a_x)w}\ll e^{-3h/2}.
\]
Thus, for sufficiently large $k_0$,
\[
 e^{-3h}\le\norm{u(a_x)w}\le e^{-h}.
\]

Finally, since $\norm{a_x}\le r_0/4$, the operator
norm of $u(a_x)^{-1}=u(-a_x)$ is uniformly bounded.
Hence \eqref{eq:pair3} gives
\[
 \lambda_1(u(a_x)\Lambda')
 \ge
 \frac{\lambda_1(\Lambda')}
      {\norm{u(-a_x)}_{\mathrm{op}}}
 \gg e^{-H}.
\]
Since $H=4(d-1)h<10dh$, increasing $k_0$ if
necessary yields
\[
 \lambda_1(u(a_x)\Lambda')\ge e^{-10dh}.
\]

As $u(a_x)\in\SL_d(\R)$, the lattice
$u(a_x)\Lambda'$ is unimodular and
$u(a_x)w$ is primitive in it. Thus all the conditions
in \eqref{eq:state} are satisfied.
\end{proof}

\begin{proof}[Proof of Proposition~\ref{prop:replace}]
Let $\mathcal G$ be the set supplied by
Lemma~\ref{lem:pair}. Its measure satisfies
\eqref{eq:volume}. Since $\mathcal G\subset\mathcal T$,
Lemma~\ref{lem:tube} gives part~(1).
The endpoint estimates in Lemmas~\ref{lem:tube}
and \ref{lem:pair} give part~(2), while
Lemma~\ref{lem:correct} gives part~(3).
Undoing the initial orthogonal change of coordinates
preserves all the estimates and the measure of
$\mathcal G$.
\end{proof}

\section{Further observations}\label{sec:further}

\subsection{Exceptional shifts for a fixed matrix}

We now fix $A$ and vary the shift $b$. Write
\[
 \Bad_A(\infty)=\{b\in\R^m:A\in\Bad_b(\infty)\}.
\]
Its complement consists of shifts for which the
normalized approximation error remains bounded
along some sequence of denominators tending to
infinity.

In \cite[Remark~1.6(2)]{Kim}, Kim asks for a lower
bound on the Hausdorff dimension of the complement
of $\Bad_A(\infty)$. The following proposition gives
such a bound by combining inhomogeneous transference
with the mass transference principle. The lower bound
also follows from the more general Hausdorff-measure
criteria of Kim and Neckrasov \cite[Theorem~1.1 and
Corollary~3.1]{KN}, together with inhomogeneous
transference. We include a direct proof.

\begin{proposition}[Exceptional shifts]\label{prop:exception}
Let $w=\widehat\omega(A^T)$ be the uniform
homogeneous exponent of $A^T$, that is, the
supremum of the exponents $w'$ for which the
inequalities
\[
 0<\norm y_\infty\le Y,\qquad
 \norm{A^Ty}_{\Z^n}\le Y^{-w'}
\]
have a solution $y\in\Z^m$ for every sufficiently
large $Y$. Then
\begin{equation}\label{eq:exception}
 \frac{m^2}{nw}
 \le\dim_H(\R^m\setminus\Bad_A(\infty))
 \le m-\frac{w-m/n}{w+1}.
\end{equation}
For $w=\infty$, the lower and upper bounds are
interpreted as $0$ and $m-1$, respectively.
\end{proposition}

\begin{proof}
The upper bound is due to Kim
\cite[Theorem~1.5]{Kim}.
For $w=\infty$, the lower bound is trivial since
$b=0$ belongs to the complement by Dirichlet's theorem.
Assume henceforth that $w$ is finite.

Fix $0<u<1/w$ and choose $u'$ with $u<u'<1/w$.
By the inhomogeneous transference theorem of Bugeaud and
Laurent \cite{BL}, for almost every $b\in\R^m$ there are
infinitely many nonzero $q\in\Z^n$ such that
\[
 \norm{Aq-b}_{\Z^m}\le\norm q_\infty^{-u'}.
\]
Since $\sqrt m\,\norm q_\infty^{-u'}\le\norm q_\infty^{-u}$
for all sufficiently large $\norm q_\infty$, the limsup
of the Euclidean balls
\[
 B(Aq+p,\norm q_\infty^{-u}),
 \qquad
 p\in\Z^m,\quad q\in\Z^n\setminus\{0\},
\]
as $\norm q_\infty\to\infty$, has full Lebesgue
measure in $\R^m$.

Put
\[
 r_q=\norm q_\infty^{-n/m},
 \qquad s=\frac{m^2u}{n}.
\]
Since $w\ge m/n$ by Dirichlet's theorem and
$u<1/w$, we have $0<s<m$. Moreover,
\[
 r_q^{s/m}=\norm q_\infty^{-u}.
\]
To apply the mass transference principle locally,
fix an open bounded ball $B_0\subset\R^m$ and retain
only centers $Aq+p$ within distance one of $B_0$.
For any bound on $\norm q_\infty$, only finitely many
such centers (with their labels $(p,q)$) are relevant.
Ordering these balls by increasing $\norm q_\infty$
therefore gives a sequence with radii tending to zero.
The enlarged balls have full Lebesgue limsup measure
in $B_0$, so the mass transference principle \cite{BV}
gives Hausdorff dimension at least $s$ for the limsup
of the balls $B(Aq+p,r_q)$ in $B_0$.

Every shift in this limsup admits arbitrarily large
denominators $q$ satisfying
\[
 \norm q_\infty^{n/m}\norm{Aq-b}_{\Z^m}\ll1,
\]
and therefore belongs to
$\R^m\setminus\Bad_A(\infty)$. Hence
\[
 \dim_H(\R^m\setminus\Bad_A(\infty))
 \ge\frac{m^2u}{n}.
\]
Letting $u\uparrow1/w$ proves the lower bound
in \eqref{eq:exception}.
\end{proof}

In particular, if $w=m/n$, then
\[
 \dim_H(\R^m\setminus\Bad_A(\infty))=m.
\]
This applies to the matrices of sublinear cusp depth
constructed above: a uniform exponent of $A^T$
strictly larger than $m/n$ implies that $A^T$ is
very well approximable, contradicting the sublinear
depth via Lemma~\ref{lem:duality} with $m,n$ interchanged.

\subsection{Null and conull sets of shifts}

For a fixed matrix $A$, Kim and Neckrasov proved that
$\Bad_A(\infty)$ is either null or conull with respect
to Lebesgue measure. In particular, it is null whenever
$A$ is nonsingular
\cite[Proposition~2.2 and Corollary~2.4]{KN}.
The escape estimates of Section~\ref{sec:rates} allow us to
realize both possibilities among singular matrices, even
when a particular shift must belong to $\Bad_A(\infty)$.

\begin{corollary}[Null and conull sets of shifts]\label{cor:null-conull}
Fix $b\in\R^m\setminus\Z^m$. Each of the sets
\[
 \begin{aligned}
 &\{A\in\Bad_b(\infty)\setminus\VWA(m,n):
       \Bad_A(\infty)\text{ is null}\},\\
 &\{A\in\Bad_b(\infty)\setminus\VWA(m,n):
       \Bad_A(\infty)\text{ is conull}\}
 \end{aligned}
\]
has Hausdorff and packing dimension $D$ and contains a
compact subset of Hausdorff and packing dimension $D$.
\end{corollary}

\begin{proof}
Put $s_k=nk\log 2$ and
\[
 \Delta_k(A)=\prod_{i=1}^d
 \min\{1,\lambda_i(\Lambda_{s_k}^\pr(A))\}.
\]
By \cite[(1.7) and Proposition~2.2]{KN}, the set
$\Bad_A(\infty)$ is null if $\sum_k\Delta_k(A)$ diverges
and conull if it converges. The choice of norm affects
$\Delta_k(A)$ by at most fixed multiplicative factors.
Since the successive minima are nondecreasing,
\[
 \min\{1,e^{-H_A^\pr(s_k)}\}^d
 \le\Delta_k(A)\le\min\{1,e^{-H_A^\pr(s_k)}\}.
\]

Apply Theorem~\ref{thm:slow} with
$\phi(t)=(2d)^{-1}\log(2+t)$. For every $A$ in the
resulting compact set and all sufficiently large $k$,
\[
 \Delta_k(A)\ge(2+s_k)^{-1/2}\gg k^{-1/2}.
\]
Thus the series diverges.

Next, fix $0<\alpha<\beta<1$ and apply
Theorem~\ref{thm:quant}. On the resulting compact set,
$H_A^\pr(t)\ge ct^\alpha$ for all sufficiently large $t$.
Hence $\Delta_k(A)\le\exp(-cs_k^\alpha)$ for all
sufficiently large $k$, and the series converges.

Both compact sets lie in $\Bad_b(\infty)\setminus\VWA(m,n)$
and have Hausdorff and packing dimension $D$. The upper
bounds follow from Theorem~\ref{thm:main}.
\end{proof}

In particular, on the second compact set,
$\R^m\setminus\Bad_A(\infty)$ has Lebesgue measure zero
and Hausdorff dimension $m$ by Proposition~\ref{prop:exception}.

\subsection{Irrational shifts}

The rational-shift construction relies on the
congruence condition $(P,R)\equiv(-a,0)\pmod N$,
which gives the identity \eqref{eq:rationalmarked}
at every time. For an irrational shift $\xi$,
replacing $\xi$ by a rational approximation $a/N$
introduces an error of size
\[
 e^{t/m}\norm{\xi-a/N}
\]
in the primal affine lattice. Thus the use of a
fixed denominator $N$ does not extend directly
to irrational shifts.

Aggarwal's upper bound \cite[Corollary~1.5]{Agg}
applies to arbitrary shifts. This leaves the following
question: does the matching lower bound hold for every
irrational shift? Equivalently, is it true that
\[
 \dim_H\Sing_\xi(m,n)=D
 \qquad
 \text{for every }\xi\in\R^m\setminus\Q^m\,?
\]
\appendix
\section{Proof of the quantitative target estimate}
\label{app:target}

We prove Lemma~\ref{lem:target}. All constants below
may depend on the fixed data of that lemma.
Write $\mu_\ell$ for the invariant probability
measure on $X_\ell$, and let $\rinj(\Gamma)\le1$
denote the injectivity radius of the orbit map
$g\mapsto g\Gamma$, with respect to a fixed
right-invariant Riemannian metric on $\SL_\ell(\R)$.

\smallskip
\noindent\emph{Effective equidistribution.}
Since $\ell\ge2$, the group $\SL_\ell(\R)$ is simple
modulo its finite center, and $\SL_\ell(\Z)$ is a
nonuniform lattice. As $G_t$ is a nontrivial diagonal
flow, its action on $X_\ell$ is exponentially
mixing by \cite[Corollary~3.5]{KM99}, applied
after passing to the quotient by the center, which
is contained in $\SL_\ell(\Z)$.
Hence, by \cite[Definition~2.2 and
Theorem~2.5]{KM20}, its full expanding
horospherical subgroup $U$ satisfies the
effective equidistribution property.

Fix a function $f\in C_c^\infty(U)$ with
$0\le f\le1$, supported in $V$ and in the unit
identity ball of $U$, such that
$I_f=\int_U f(u)\,du>0$. There exist $s\in\N$ and
$\beta,c>0$ such that, whenever
\[
 T\ge c(1+\log\rinj(\Gamma)^{-1}),
\]
we have, for every $\psi\in C_c^\infty(X_\ell)$,
\begin{equation}\label{eq:ee}
 \left|
 \int_U f(u)\psi(G_Tu\Gamma)\,du
 -I_f\mu_\ell(\psi)
 \right|
 \ll_f e^{-\beta T}
 \max\{\norm\psi_{C^1},\norm\psi_{s,2}\}.
\end{equation}
Here the norms are defined using derivatives along
the left action of a fixed Lie algebra basis.
The $C^1$ norm is the maximum of the supremum
norms of derivatives through order one, and $\norm{\cdot}_{s,2}$ is the Sobolev norm given
by the square root of the sum of squared $L^2(\mu_\ell)$
norms of derivatives through order $s$.

\smallskip
\noindent\emph{Injectivity radius.}
Since $\Gamma$ is unimodular, Minkowski's second
theorem gives
\[
 \prod_{i=1}^{\ell}\lambda_i(\Gamma)\ll1.
\]
Using $\lambda_i(\Gamma)\ge\lambda_1(\Gamma)
\ge e^{-C_0k}$, we obtain
\[
 \lambda_\ell(\Gamma)\ll e^{(\ell-1)C_0k}.
\]
Thus there exist $\ell$ linearly independent
vectors $v_1,\ldots,v_\ell\in\Gamma$ satisfying
\[
 \norm{v_i}\ll e^{(\ell-1)C_0k}.
\]

Suppose that $g\Gamma=\Gamma$ and
\[
 \norm{g-I}_{\mathrm{op}}
 <c_1e^{-\ell C_0k},
\]
where $c_1>0$ is sufficiently small.
For each $i$, we have $gv_i-v_i\in\Gamma$ and
\[
 \norm{gv_i-v_i}
 \le\norm{g-I}_{\mathrm{op}}\norm{v_i}
 <e^{-C_0k}\le\lambda_1(\Gamma).
\]
It follows that $gv_i=v_i$ for every $i$.
Since the vectors $v_i$ span $\R^\ell$, we have
$g=I$.

Now suppose that $h_1\Gamma=h_2\Gamma$, where
$h_1,h_2$ lie in an identity ball of radius
$c_2e^{-\ell C_0k}$ for sufficiently small $c_2>0$.
Then $h_2^{-1}h_1$ stabilizes $\Gamma$ and satisfies
the preceding bound on its distance from the
identity. Hence $h_1=h_2$, proving
\[
 \rinj(\Gamma)\gg e^{-\ell C_0k}.
\]

\smallskip
\noindent\emph{A cutoff for the target.}
Fix an injective exponential chart
$Z\mapsto\exp(Z)\Z^\ell$ at $\Z^\ell$ in $X_\ell$.
Choose a smooth function
$\rho:\mathfrak{sl}_\ell(\R)\to[0,1]$ supported
in the unit ball and equal to one on the
half-unit ball.

Put $\epsilon=e^{-Lk}$, choosing the fixed constant
$L>0$ sufficiently large that the closed ball of
radius $\epsilon$ lies in the chart for every $k\ge1$.
Define
\[
 \psi_0(\exp(Z)\Z^\ell)=\rho(Z/\epsilon)
\]
in the chart, and extend $\psi_0$ by zero outside
the chart. Set
\[
 g_0=D_0^{-1}A_0,\qquad
 \psi(x)=\psi_0(g_0^{-1}x).
\]
Then $\psi\in C_c^\infty(X_\ell)$ and
$0\le\psi\le1$.

For every $x\in\operatorname{supp}\psi$, we may
write $x=g_0\exp(Z)\Z^\ell$ with $\norm Z\le\epsilon$.
Consequently,
\[
 \begin{aligned}
 D_0x
 &=A_0\exp(Z)\Z^\ell\\
 &=\exp(A_0ZA_0^{-1})A_0\Z^\ell.
 \end{aligned}
\]
By the assumed bounds on $A_0$ and $A_0^{-1}$,
\[
 \norm{A_0ZA_0^{-1}}
 \le e^{2C_0k}\epsilon
 =e^{-(L-2C_0)k}.
\]
Since $W$ is a fixed open neighborhood of the
identity, choosing $L$ sufficiently large ensures
that $\exp(A_0ZA_0^{-1})\in W$. Thus
\[
 \operatorname{supp}\psi
 \subset D_0^{-1}WA_0\Z^\ell.
\]

The invariant measure $\mu_\ell$ has positive
smooth density in the fixed exponential chart.
Since $\rho$ is equal to one on the half-unit
ball and $\dim X_\ell=\ell^2-1$, we have
\[
 \mu_\ell(\psi_0)\gg\epsilon^{\ell^2-1}.
\]
By invariance of $\mu_\ell$ under translation
by $g_0$, it follows that
\[
 \mu_\ell(\psi)=\mu_\ell(\psi_0)
 \gg\epsilon^{\ell^2-1}.
\]

We next estimate the derivatives of $\psi$.
On a fixed smaller chart containing the support,
the Lie algebra differentiation operators have
smooth bounded coefficients (as do all their fixed-order
derivatives). The chain rule therefore bounds every
order-$j$ derivative of $\psi_0$ in supremum norm
by $O_j(\epsilon^{-j})$.
Moreover, the assumed bounds on $D_0$ and $A_0$
give
\[
 \max\{\norm{g_0}_{\mathrm{op}},
       \norm{g_0^{-1}}_{\mathrm{op}}\}
 \le e^{2C_0k}.
\]
Since $\Ad(g_0^{-1})Z=g_0^{-1}Zg_0$, we obtain
\[
 \norm{\Ad(g_0^{-1})}_{\mathrm{op}}
 \ll e^{4C_0k}.
\]

For $Z\in\mathfrak{sl}_\ell(\R)$, write
\[
 \mathcal D_Z\varphi(x)
 =\left.\frac{d}{dt}\right|_{t=0}
   \varphi(\exp(tZ)x).
\]
The definition of $\psi$ gives
\[
 \mathcal D_Z\psi(x)
 =\bigl(\mathcal D_{\Ad(g_0^{-1})Z}\psi_0\bigr)
   (g_0^{-1}x).
\]
Iterating this identity, we see that derivatives
of order $j$ of $\psi$ along the fixed Lie algebra
basis are bounded in supremum norm by
\[
 O_j(e^{4jC_0k}\epsilon^{-j}).
\]
The same bounds hold for their $L^2(\mu_\ell)$
norms, since $\mu_\ell$ is a probability measure.
Recalling that $\epsilon=e^{-Lk}$, we conclude
that there exist fixed constants $C_1,C_2>0$
such that
\[
 \mu_\ell(\psi)\ge e^{-C_1k},
 \qquad
 \max\{\norm\psi_{C^1},\norm\psi_{s,2}\}
 \le e^{C_2k}.
\]

\smallskip
\noindent\emph{Conclusion.}
By the injectivity-radius estimate, \eqref{eq:ee}
applies whenever $T\ge Mk$, provided $M$ is
sufficiently large. In particular,
\[
 \int_U f(u)\psi(G_Tu\Gamma)\,du
 \ge I_f e^{-C_1k}
      -O_f(e^{-\beta T+C_2k}).
\]
Increasing $M$ further so that the error is at most
$\tfrac12 I_f e^{-C_1k}$ for every $k\ge1$ and
$T\ge Mk$ (possible since $\beta>0$), we obtain
\[
 \int_U f(u)\psi(G_Tu\Gamma)\,du
 \ge\tfrac12 I_f e^{-C_1k}.
\]

Since $0\le f,\psi\le1$, $\operatorname{supp}f
\subset V$, and
$\operatorname{supp}\psi\subset
D_0^{-1}WA_0\Z^\ell$, the integrand is bounded
above by the indicator function of
\[
 \{u\in V:D_0G_Tu\Gamma\in WA_0\Z^\ell\}.
\]
Consequently,
\[
 |\{u\in V:D_0G_Tu\Gamma\in WA_0\Z^\ell\}|
 \ge\tfrac12 I_f e^{-C_1k}
 \ge e^{-Ck}
\]
for some fixed constant $C>0$.
This proves Lemma~\ref{lem:target}.

\end{document}